\RequirePackage{fix-cm}
\documentclass[3p,12pt]{elsarticle}

\usepackage{amsmath,amssymb,mathtools,bm,amsthm,mathrsfs}
\DeclareFontFamily{U}{rsfs}{\skewchar\font127 }
\DeclareFontShape{U}{rsfs}{m}{n}{%
  <-6>  rsfs5
  <6-8> rsfs7
  <8->  rsfs10
}{}
\usepackage{booktabs,multirow,array,tabularx}
\usepackage{adjustbox}
\usepackage{graphicx}
\usepackage{placeins}
\usepackage{algorithm}
\usepackage{algpseudocode}
\usepackage{enumitem}
\usepackage{microtype}
\usepackage[hidelinks]{hyperref}
\usepackage[nameinlink,noabbrev]{cleveref}
\crefformat{appendix}{#2#1#3}\Crefformat{appendix}{#2#1#3}
\crefformat{subappendix}{#2#1#3}\Crefformat{subappendix}{#2#1#3}
\crefrangeformat{appendix}{#3#1#4--#5#2#6}\Crefrangeformat{appendix}{#3#1#4--#5#2#6}
\crefmultiformat{appendix}{#2#1#3}{ and #2#1#3}{, #2#1#3}{ and #2#1#3}\Crefmultiformat{appendix}{#2#1#3}{ and #2#1#3}{, #2#1#3}{ and #2#1#3}
\usepackage{lineno}

\journal{Journal of Computational Physics}
\biboptions{sort&compress}

\newtheorem{theorem}{Theorem}[section]
\newtheorem{lemma}{Lemma}[section]

\newtheorem{proposition}{Proposition}[section]
\newtheorem{remark}{Remark}[section]

\newcommand{\R}{\mathbb{R}}
\newcommand{\E}{\mathbb{E}}
\newcommand{\norm}[1]{\left\lVert #1 \right\rVert}
\newcommand{\ip}[2]{\left\langle #1,#2 \right\rangle}
\newcommand{\diag}{\operatorname{diag}}
\newcommand{\orth}{\operatorname{orth}}
\newcommand{\rank}{\operatorname{rank}}

\newcommand{\Ker}{\operatorname{ker}}
\newcommand{\Range}{\operatorname{range}}
\newcommand{\cL}{\mathcal{L}}
\newcommand{\cP}{\mathcal{P}}
\newcommand{\cF}{\mathcal{F}}
\newcommand{\cE}{\mathcal{E}}
\newcommand{\cH}{\mathcal{H}}
\newcommand{\cG}{\mathcal{G}}
\newcommand{\cJ}{\mathcal{J}}
\newcommand{\cS}{\mathcal{S}}
\newcommand{\bmxi}{\bm{\xi}}
\newcommand{\bk}{\bm{k}}
\newcommand{\ba}{\mathbf{a}}
\newcommand{\bx}{\mathbf{x}}
\newcommand{\eps}{\varepsilon}
\newcommand{\Kb}{\mathsf{K}}
\newcommand{\Lb}{\mathsf{L}}

\begin{document}

\begin{frontmatter}

\title{Stochastic-LegONet: Structure-preserving dynamical low-rank uncertainty propagation with reusable neural operator blocks}

\author[inst1]{Cindy Xiangrui Kong\fnref{eq}}
\ead{kong146@purdue.edu}
\author[inst1]{Yueqi Wang\fnref{eq}}
\ead{wang7406@purdue.edu}
\author[inst1,inst2]{Guang Lin\corref{cor1}}
\ead{guanglin@purdue.edu}
\cortext[cor1]{Corresponding author.}
\fntext[eq]{These authors contributed equally to this work.}
\address[inst1]{Department of Mathematics, Purdue University, West Lafayette, IN 47907, USA}
\address[inst2]{School of Mechanical Engineering, Purdue University, West Lafayette, IN 47907, USA}

\begin{abstract}
We present Stochastic-LegONet, a rank-adaptive, structure-preserving method for
time-dependent partial differential equations with random inputs. The equation is
assembled from reusable blocks: scalar generators, learned once and then frozen, act
through coefficient ports that carry the random input, so that the same generators
serve different equations and probability laws without retraining. All blocks advance
one low-rank factorization of the weighted ensemble, whose physical and stochastic
bases adapt within every block action. Paired enrichment adds the directions that
are new in both bases, which one-sided basis updates miss within a splitting substep.
Dissipative and Hamiltonian blocks keep the decay or conservation of their
generators after recompression, up to explicit tolerances. For Hamiltonian blocks,
cotangent enrichment and a minimum-norm skew correction reduce the mismatch between
the reduced and Galerkin fields. We prove a first-order finite-horizon error bound that separates the
block approximation, closure, mismatch, integration, and recompression errors. On Allen--Cahn, Burgers,
and advection--diffusion--reaction problems with up to \(60\) random dimensions, two
frozen generators give terminal state errors below \(0.9\%\) relative to the full
ensemble in the three rollout comparisons, lower terminal errors than Fourier neural operator and DeepONet time-steppers trained
for each problem, and speedups of \(5.04\)--\(19.2\times\). In the Allen--Cahn
sample-size study, peak GPU memory is reduced by factors of \(4.14\)--\(6.30\).

\end{abstract}


\end{frontmatter}


\section{Introduction}
\label{sec:intro}

Uncertainty propagation for time-dependent partial differential equations
(PDEs) with random coefficients, initial data, and forcing requires the evolution
of many realizations of the solution. A direct ensemble solver evaluates every
spatial operator on every realization, so that its cost and storage grow with the
product of the number of spatial coefficients and the number of stochastic samples, even when the realizations admit a
compact shared representation. Two lines of work reduce this cost: low-rank methods
compress the ensemble, and learned operators replace the solver.

Polynomial chaos represents the random dependence in a fixed law-adapted basis
\cite{XiuKarniadakis2002}. Dynamically orthogonal (DO) and dynamically bi-orthogonal
(DyBO) methods instead evolve physical modes and stochastic coefficients in time
\cite{SapsisLermusiaux2009,ChengHouZhang2013DyBOI}, with mode adaptation
\cite{ChengHouZhang2013DyBOII}, and are closely related to dynamical low-rank (DLR)
approximation \cite{KochLubich2007}. For random parabolic problems, DLR has error and
stability analyses \cite{MusharbashNobileZhou2015,KazashiNobileVidlickova2021}; it
has been applied to stochastic Burgers dynamics \cite{KuschEtAl2022BurgersUQ}, and
neural networks can learn DO and biorthogonal representations
\cite{ZhangGuoKarniadakis2020}. Robust time integration is provided by
projector-splitting and basis-update-and-Galerkin (BUG) integrators
\cite{LubichOseledets2014,CerutiLubich2022}, with rank-adaptive, parallel, midpoint,
and implicit variants
\cite{CerutiKuschLubich2022,CerutiKuschLubich2024Parallel,CerutiEinkemmerKuschLubich2024,AppeloCheng2025};
randomized DLR supports operator splitting \cite{WuZhaoGu2025}, and recent surveys
are \cite{Bachmayr2023,EinkemmerEtAl2024Review}. Residual enrichment recovers
directions that the basis update misses
\cite{DektorRodgersVenturi2021,HauckSchnake2023}. Conservative DLR preserves kinetic moments, also under truncation and rank adaptation
\cite{EinkemmerJoseph2021,EinkemmerOstermannScalone2023}, symplectic DLR
\cite{MusharbashNobileVidlickova2020,HesthavenPagliantiniRipamonti2022} and
Poisson-preserving reduction \cite{HesthavenPagliantini2021Poisson} preserve
Hamiltonian structure, and gradient-preserving and adaptive hyper-reduction address
nonlinear Hamiltonians \cite{PagliantiniVismara2023Gradient,PagliantiniVismara2025}.
For general nonlinearities, the cost is reduced by sparse sampling, with the discrete
empirical interpolation method \cite{ChaturantabutSorensen2010DEIM} and its variants
for time-dependent bases \cite{NaderiBabaee2023,DonelloEtAl2023TDBCUR}.

In operator learning, the Fourier neural operator
(FNO) and DeepONet learn solution maps of parameterized PDE families
\cite{LiEtAl2021FNO,LuEtAl2021DeepONet,KovachkiEtAl2023NeuralOperator}, and
foundation models are pretrained across equations \cite{HerdeEtAl2024}. Such models
are trained or fine-tuned on trajectory data and, as autoregressive time-steppers,
accumulate error over long rollouts \cite{LippeEtAl2023}. A second direction learns
physical mechanisms instead of solution maps: port-Hamiltonian and pseudo-Hamiltonian
networks \cite{NearyTopcu2023,EidnesLye2024} impose structure on the learned terms,
and CompNO composes pretrained operator blocks
\cite{HmidaEtAl2026CompNO,HmidaEtAl2026CompNOFluid}. In our previous work, LegONet
\cite{ZhangWangLin2026LegONet} separates mechanism learning from time integration:
scalar generators, learned or analytic, act on a common physical baseplate through
metric and Poisson ports, and are recomposed into new equations without retraining.
Our subsequent extensions treat arbitrary domains \cite{ZhangWangLin2026gLegONet}, localized
high-frequency dynamics \cite{ZhangEtAl2026PatchLegONet}, and coefficient-dependent
multiscale finite-element spaces \cite{WangKongLin2026MultiscaleLegONet}.

The two lines are complementary. Low-rank propagation avoids the cost of the full
ensemble, but is formulated for one right-hand side at a time; a block library is
reusable across equations, but, applied sample by sample, repeats every block evaluation
across the realizations. The typed block form is,
moreover, well suited to uncertainty propagation: the random input enters a block
only through its port or residual term, so a change of the probability law or of the stochastic
dimension leaves the generators unchanged, and each dissipative or Hamiltonian block
carries a scalar functional whose decay or conservation a reduced model can inherit
block by block.

Combining the two lines is nevertheless not a matter of applying a low-rank
integrator to a learned right-hand side, for three reasons. First, in a splitting
scheme, each block acts only during its own substep, so the directions that it
excites outside both the physical and the stochastic space must be captured within
that substep. Second, a structure-preserving reduced Hamiltonian block applies the
reduced port to the projected gradient of the generator, so the approximation space
has to represent two objects, the block field and the generator gradient. A space
built for the field alone still conserves the Hamiltonian, but its reduced field can
differ substantially from the Galerkin projection of the full dynamics. Third, the
conservation or dissipation of each block has to survive the rank truncation that
follows it.

\begin{figure}[!tbp]
\centering
\includegraphics[width=0.97\linewidth]{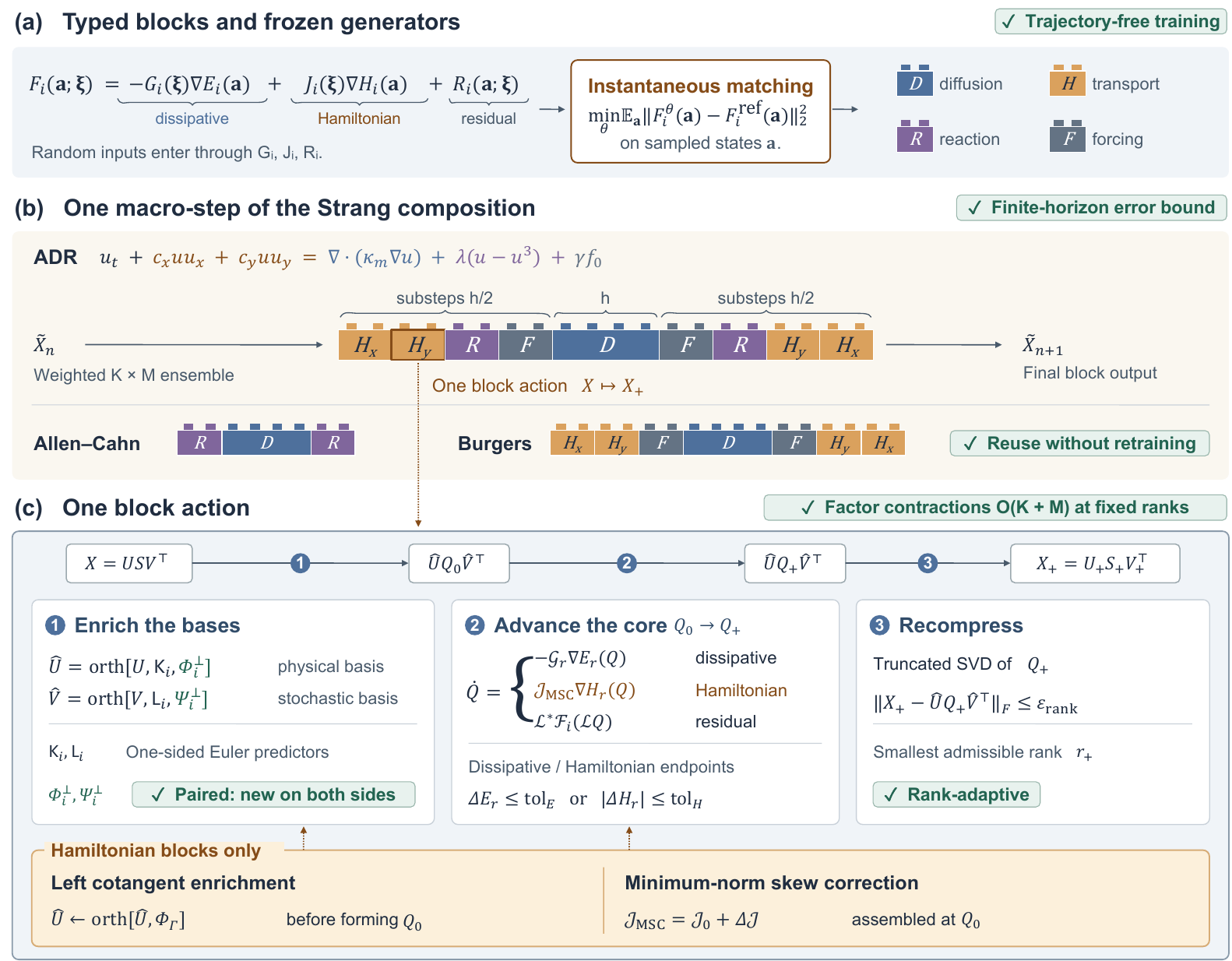}
\caption{Stochastic-LegONet workflow. (a) Generators are trained without trajectories to match reference block actions \(F_i^{\rm ref}\), then frozen and combined with analytic blocks. (b) Strang composition advances a shared weighted ensemble. (c) Each block action enriches the bases, advances the reduced core, and recompresses. Hamiltonian blocks add cotangent directions before forming \(Q_0\) and assemble the skew correction at \(Q_0\).}
\label{fig:workflow}
\end{figure}

We introduce Stochastic-LegONet, which propagates a weighted ensemble through
frozen LegONet blocks in low-rank form (\Cref{fig:workflow}). The contributions are:
\begin{enumerate}[label=(C\arabic*),leftmargin=2.6em]
\item \textbf{Blockwise low-rank propagation with plug-and-play generators.} Generators
are recomposed into new equations and probability laws without
retraining, and all blocks advance one shared rank-adaptive factorization
(\Cref{sec:dynamic}).
\item \textbf{Structure-preserving blocks.} Every dissipative or Hamiltonian block
keeps the decay or conservation of its generator after recompression, up to explicit
tolerances; cotangent enrichment and a minimum-norm skew correction keep the
Hamiltonian blocks accurate (\Cref{sec:dynamic,sec:structure}).
\item \textbf{Low computational and storage cost.}
At fixed ranks, computational cost and state storage grow additively with the
number of spatial coefficients and the number of stochastic samples,
rather than with their product (\Cref{sec:cost}).
\item \textbf{Rigorous error analysis.} We prove a first-order finite-horizon error
bound that separates the block approximation, closure, mismatch, integration, and recompression errors
(\Cref{sec:errorcomplexity}); ablations show that each component of the method is
needed (\Cref{sec:burgers20}).
\end{enumerate}

The paper is organized as follows. \Cref{sec:problem} formulates the full-ensemble
problem and the typed blocks. \Cref{sec:dynamic} presents the blockwise propagation
on a shared low-rank state, and \Cref{sec:structure} the additional operations for
Hamiltonian blocks. \Cref{sec:errorcomplexity} gives the error analysis and the cost
model. \Cref{sec:numerics} reports experiments on Allen--Cahn, Burgers, and
advection--diffusion--reaction (ADR) problems, and \Cref{sec:conclusion} concludes.

\section{Problem formulation}
\label{sec:problem}

\subsection{Uncertain time-dependent PDE and quantities of interest}

Let \(\Omega\subset\R^{d_x}\) be a physical domain, \(T>0\) a final time, and
\(\bmxi\in\Xi\subset\R^{d_\xi}\) a random vector with probability law \(\rho\).  We consider a time-dependent PDE whose right-hand side is a sum of \(N_{\rm blk}\) mechanisms with random coefficients,
\begin{equation}
\partial_t u(\bx,t,\bmxi)
=
\sum_{i=1}^{N_{\rm blk}}
\mathcal N_i\bigl(u;\bmxi\bigr)(\bx,t),
\qquad
u(\bx,0,\bmxi)=u_0(\bx,\bmxi),
\label{eq:uncertain_pde}
\end{equation}
with boundary conditions on \(\partial\Omega\).  Each \(\mathcal N_i\) is an operator of one type (transport, diffusion, reaction) with coefficients depending on \(\bmxi\), or a forcing term \(f(\bx,\bmxi)\) independent of \(u\).  The quantities of interest are the law of \(u(\cdot,T,\bmxi)\) and its moments, in particular the mean \(\E_\rho[u(\bx,T,\bmxi)]\) and the pointwise variance.
These are approximated by a positive sample rule
\begin{equation}
\{(\bmxi^{(s)},w_s)\}_{s=1}^{M},
\qquad
w_s>0,
\qquad
\sum_{s=1}^{M}w_s=1,
\label{eq:sample_rule}
\end{equation}
of quadrature, quasi-Monte Carlo, or Monte Carlo type, through the weighted sample mean and variance.
The computational task is to propagate the \(M\) realizations \(u(\cdot,t,\bmxi^{(s)})\) to time \(T\). The right-hand side of \eqref{eq:uncertain_pde} is assembled from mechanisms to be treated as reusable components.

\subsection{Physical baseplate and the full-ensemble problem}

Following LegONet \cite{ZhangWangLin2026LegONet}, let \(\Phi_b(\bx) = \bigl[ \phi_1^{(b)}(\bx),\ldots,\phi_K^{(b)}(\bx) \bigr]\)
be a fixed physical baseplate and write
\[
u_K(\bx,t,\bmxi)
=
u_{\rm lift}(\bx,\bmxi)
+
\Phi_b(\bx)\,\ba(t,\bmxi),
\qquad
\ba(t,\bmxi)\in\R^K,
\]
where \(u_{\rm lift}\) is a boundary lifting term.  Discretizing each mechanism of \eqref{eq:uncertain_pde} on the baseplate gives the semidiscrete system
\begin{equation}
\frac{d\ba}{dt}
=
\sum_{i=1}^{N_{\rm blk}}
F_i(\ba;\bmxi),
\label{eq:block_decomposition}
\end{equation}
with \(F_i:\R^K\times\Xi\to\R^K\) the discrete counterpart of \(\mathcal N_i\).  For the sample rule \eqref{eq:sample_rule}, let \(\ba_s(t)=\ba(t,\bmxi^{(s)})\), \(A(t)=[\ba_1(t),\ldots,\ba_M(t)]\in\R^{K\times M}\), and \(W=\diag(w_1,\ldots,w_M)\).  The stochastic state is the weighted ensemble matrix \(X(t) = A(t)W^{1/2}\in\R^{K\times M}\).
With this scaling, \(\norm{X}_F^2=\sum_s w_s\norm{\ba_s}_2^2\), so Frobenius norms and inner products of weighted ensembles are the weighted sample averages used throughout.  The block field \(\cF_i(X)\) on the weighted ensemble is defined columnwise,
\begin{equation}
\bigl(\cF_i(X)\bigr)_{:s}
=
\sqrt{w_s}\,
F_i\!\left(
\frac{X_{:s}}{\sqrt{w_s}};\bmxi^{(s)}
\right);
\label{eq:weighted_block}
\end{equation}
each column is the samplewise block applied to realization \(s\), rescaled by \(\sqrt{w_s}\), and the columns are decoupled.  The \(M\) realizations of \eqref{eq:block_decomposition} then form one matrix differential equation,
\begin{equation}
\dot X
=
\sum_{i=1}^{N_{\rm blk}}\cF_i(X),
\qquad
X(0)=\bigl[\sqrt{w_1}\ba_1(0),\ldots,\sqrt{w_M}\ba_M(0)\bigr].
\label{eq:ensemble_mde}
\end{equation}
Integrating \eqref{eq:ensemble_mde} directly is the \emph{full-ensemble} method: it stores \(KM\) scalars and evaluates every block on all \(M\) samples.  It is the reference for accuracy, wall time, and memory.

\subsection{Typed blocks: generators and coefficient ports}
\label{sec:ensemble_functionals}

A typed block has the LegONet form
\begin{equation}
F_i(\ba;\bmxi)
=
-G_i(\bmxi)\nabla_{\ba}E_i(\ba)
+
J_i(\bmxi)\nabla_{\ba}H_i(\ba)
+
R_i(\ba;\bmxi),
\label{eq:legonet_typed}
\end{equation}
where \(G_i(\bmxi)=G_i(\bmxi)^\top\succeq0\) is a metric port,
\(J_i(\bmxi)^\top=-J_i(\bmxi)\) is a Poisson port, and
\(R_i\) is an unstructured residual.  We call a block dissipative, Hamiltonian, or residual if it contains only the first, second, or third term of \eqref{eq:legonet_typed}; a forcing term is a residual block independent of \(\ba\).  The \emph{generator} \(E_i\) or \(H_i\) is a scalar function of the coefficient vector alone.  It may be analytic or learned; a learned generator is written \(E_i^\theta\) or \(H_i^\theta\).  The random input acts only through the realized \emph{ports} \(G_i(\bmxi)\) and \(J_i(\bmxi)\), and through the residual terms.  A dissipative or Hamiltonian block therefore consists of a generator and a port; changing the probability law or the stochastic dimension changes the realized ports, not the generator.

For a fixed block, we omit the index \(i\).  On the ensemble, a generator induces a weighted aggregate functional,
\begin{equation}
\cE_W(X)
=
\sum_{s=1}^{M}
w_s
E\!\left(
\frac{X_{:s}}{\sqrt{w_s}}
\right),
\qquad
\cH_W(X)
=
\sum_{s=1}^{M}
w_s
H\!\left(
\frac{X_{:s}}{\sqrt{w_s}}
\right),
\label{eq:aggregate_energy}
\end{equation}
with gradients \(\Gamma_E=\nabla_X\cE_W\) and \(\Gamma_H=\nabla_X\cH_W\), given columnwise by \(\Gamma_E(X)_{:s}=\sqrt{w_s}\,\nabla_{\ba}E(\ba_s)\) and \(\Gamma_H(X)_{:s}=\sqrt{w_s}\,\nabla_{\ba}H(\ba_s)\), where \(\ba_s=X_{:s}/\sqrt{w_s}\).  The realized ports \(G_s=G(\bmxi^{(s)})\) and \(J_s=J(\bmxi^{(s)})\) define the ensemble operators \((\mathscr G Z)_{:s}=G_sZ_{:s}\) and \((\mathscr J Z)_{:s}=J_sZ_{:s}\), which satisfy
\begin{equation}
\ip{Z}{\mathscr G Z}_F\ge0,
\qquad
\ip{Y}{\mathscr J Z}_F
=
-\ip{\mathscr J Y}{Z}_F
\qquad\text{for all } Y,Z\in\R^{K\times M}.
\label{eq:ambient_algebra}
\end{equation}
In this notation, the block field \eqref{eq:weighted_block} of a typed block is
\(\cF_i(X)=-\mathscr G_i\,\Gamma_{E_i}(X)+\mathscr J_i\,\Gamma_{H_i}(X)+\mathcal R_i(X)\),
with \(\bigl(\mathcal R_i(X)\bigr)_{:s}=\sqrt{w_s}\,R_i(X_{:s}/\sqrt{w_s};\bmxi^{(s)})\).  By \eqref{eq:ambient_algebra}, along its own flow \(\dot X=\cF_i(X)\), a dissipative block does not increase \(\cE_W\) and a Hamiltonian block conserves \(\cH_W\).

\subsection{The compressed compositional method}

The method of Sections~\ref{sec:dynamic} and~\ref{sec:structure} replaces the full-ensemble state by a rank-adaptive factorization \(X(t)\approx U(t)S(t)V(t)^\top\), \(r(t)\ll\min(K,M)\), and advances it by composing one finite-step map per block.  Three properties characterize it.
\begin{enumerate}[label=(P\arabic*),leftmargin=2.6em]
\item \emph{Adaptive accuracy.}  The rank is selected online from a tolerance.  \Cref{sec:errorcomplexity} bounds the error \(\norm{USV^\top-X}_F\) in terms of the time step, the tolerance, and block-level defects.
\item \emph{Aggregate structure.}  Each block map preserves, on the compressed state, the aggregate structure of its type, conservation of \(\cH_W\) for Hamiltonian blocks and decay of \(\cE_W\) for dissipative blocks, up to explicit tolerances.
\item \emph{Reuse.}  Block maps act on a shared low-rank state through the typed interface \eqref{eq:legonet_typed}, so that generators validated once are composed into different target equations and propagated under different laws and sample rules without retraining.
\end{enumerate}
\Cref{sec:dynamic} defines the blockwise update and establishes (P2), \Cref{sec:structure} adds the operations that Hamiltonian blocks need, and \Cref{sec:errorcomplexity} establishes (P1).

\section{\texorpdfstring{Blockwise}{Blockwise} propagation on a shared low-rank state}
\label{sec:dynamic}

We advance the ensemble equation \eqref{eq:ensemble_mde} by Strang splitting \cite{Strang1968,McLachlanQuispel2002,HairerLubichWanner2006}: with the blocks ordered \(1,\ldots,N_{\rm blk}\), one macro-step of length \(h\) is
\begin{equation}
	\widetilde\cS_h
	=
	\mathcal B_{1}^{h/2}\circ\cdots\circ\mathcal B_{N_{\rm blk}-1}^{h/2}
	\circ\mathcal B_{N_{\rm blk}}^{h}\circ
	\mathcal B_{N_{\rm blk}-1}^{h/2}\circ\cdots\circ\mathcal B_{1}^{h/2},
	\label{eq:general_composition}
\end{equation}
where \(\mathcal B_i^{\tau}\) advances the state by block \(i\) alone over a substep \(\tau\), and the rightmost map acts first.  We write \(\cS_h\) for the same composition with the exact block flows \(\varphi_i^\tau\) of \(\dot X=\cF_i(X)\).  The block map \(\mathcal B_i^\tau\) acts on a low-rank factorization of \(X\) that all blocks share and whose rank adapts from block to block (\Cref{sec:composition}).  The factorization is enlarged by the directions the block may excite (\Cref{sec:candidate}), the block is advanced on the enlarged bases (\Cref{sec:time}), and the result is compressed again (\Cref{sec:recompression}).  Hamiltonian blocks require one further enlargement and a correction of the reduced Poisson port (\Cref{sec:structure}).

\subsection{Low-rank state and notation}
\label{sec:composition}

We approximate \(X(t)\) by \(U(t)S(t)V(t)^\top\), \(U^\top U=I\), \(V^\top V=I\),
with \(U(t)\in\R^{K\times r(t)}\), \(S(t)\in\R^{r(t)\times r(t)}\), \(V(t)\in\R^{M\times r(t)}\).  The columns of \(U\) and \(V\) span the physical and the stochastic subspace of the approximation.  In this section and in \Cref{sec:structure}, \(\cF_i\) denotes the implemented block field, and the superscript \(\theta\) of a learned generator is omitted.

Within one block action, we write \(h_i\in\{h/2,h\}\) for the substep, \(X=USV^\top\) of rank \(r\) for the \emph{entry state} that the block receives, and \(X_+=U_+S_+V_+^\top\) of rank \(r_+\) for the state it returns.  In between, the block works on temporary orthonormal bases \(\widehat U\in\R^{K\times r_U}\) and \(\widehat V\in\R^{M\times r_V}\), the \emph{candidate bases}, whose ranges contain those of \(U\) and \(V\); a state on the candidate is \(\widehat UQ\widehat V^\top\) with \emph{core} \(Q\in\R^{r_U\times r_V}\).

\subsection{Candidate space}
\label{sec:candidate}

The candidate bases combine three groups of directions: the retained bases themselves, one-sided predictions in the physical and in the stochastic index, and paired directions that are new in both.

\emph{One-sided predictions.}  These solve the BUG basis-update equations \cite{CerutiLubich2022,CerutiKuschLubich2022} on \([0,h_i]\),
\begin{equation}
	\begin{aligned}
		\dot \Kb_i(\tau)
		&=
		\cF_i\!\left(\Kb_i(\tau)V^\top\right)V,
		&
		\Kb_i(0)&=US,
		\\
		\dot \Lb_i(\tau)
		&=
		\cF_i\!\left(U\Lb_i(\tau)^\top\right)^\top U,
		&
		\Lb_i(0)&=VS^\top,
	\end{aligned}
	\label{eq:bug_predictors}
\end{equation}
with \(\Kb_i(\tau)\in\R^{K\times r}\) and \(\Lb_i(\tau)\in\R^{M\times r}\).  Only the column spaces of the endpoints are used, and we take their explicit Euler approximations \(\Kb_i=US+h_i\cF_i(X)V\) and \(\Lb_i=VS^\top+h_i\cF_i(X)^\top U\).

\emph{Paired directions.}
The predictors \eqref{eq:bug_predictors} move the physical basis inside the stochastic span of \(V\) and the stochastic basis inside the physical span of \(U\).  A direction of the block field that is new on both sides lies in the normal component
\[
R_{\perp,i}(X)
=
(I_K-UU^\top)\,
\cF_i(X)\,
(I_M-VV^\top),
\]
the \emph{paired normal residual}, which is the modeling-error term of the error bounds for dynamical low-rank approximation \cite{KochLubich2007,CerutiLubich2022}.  One-sided updates recover it only one step later, once one of the two factors has moved \cite{HauckSchnake2023,DektorRodgersVenturi2021}.  In a composition, each block acts only during its own substep, so this delay would lose an \(O(h_i)\) contribution of the current block, one order above the \(O(h_i^2)\) recompression tolerance of \Cref{sec:recompression}.  We therefore add the dominant directions of \(R_{\perp,i}\) to the candidate within the substep.

For a prescribed cap \(q_F^{\max}\), these directions are taken from the leading singular triplets of \(R_{\perp,i}\),
\begin{equation}
	R_{\perp,i}
	\approx
	\Phi_i^{\perp}\,\Sigma_i^{\perp}\,(\Psi_i^{\perp})^\top,
	\qquad
	\Sigma_i^{\perp}=\diag(\sigma_{i,1}^{\perp},\ldots,\sigma_{i,q_F^{\max}}^{\perp}),
	\label{eq:residual_lowrank}
\end{equation}
with \(\sigma_{i,1}^{\perp}\ge\cdots\ge\sigma_{i,q_F^{\max}}^{\perp}\ge0\), \(U^\top\Phi_i^\perp=0\), and \(V^\top\Psi_i^\perp=0\).  The triplets are computed by a direct singular value decomposition (SVD) or by a randomized range finder \cite{HalkoMartinssonTropp2011}.  With the direct SVD, the number \(q_F\le q_F^{\max}\) of accepted pairs is the smallest \(q\) whose discarded tail \((\sum_{j>q}(\sigma_{i,j}^{\perp})^2)^{1/2}\) is below a prescribed acceptance fraction of \(\norm{R_{\perp,i}}_F\), or \(q_F^{\max}\) if the threshold is not reached within the cap; with the randomized range finder, \(q_F\) is fixed.  The fraction is given in \Cref{app:candidate_parameters}.

\emph{Candidate bases.}  The three groups are concatenated and orthonormalized,
\begin{equation}
	\widehat U
	=
	\orth\!\bigl[
	U,\,
	\Kb_i,\,
	\Phi_i^{\perp}(:,1\!:\!q_F)
	\bigr],
	\qquad
	\widehat V
	=
	\orth\!\bigl[
	V,\,
	\Lb_i,\,
	\Psi_i^{\perp}(:,1\!:\!q_F)
	\bigr],
	\label{eq:field_candidate}
\end{equation}
where \(\orth[\cdot]\) keeps only the numerically independent columns, so that \(r\le r_U,r_V\le 2r+q_F\).  For a Hamiltonian block, \Cref{sec:cotangent} appends \(q_\Gamma\) further columns to \(\widehat U\).

\subsection{Reduced block dynamics}
\label{sec:time}

On the candidate bases, a block is advanced as a reduced system.  Define the lift and its adjoint,
\begin{equation}
\cL Q
=
\widehat UQ\widehat V^\top,
\qquad
\cL^\ast Z
=
\widehat U^\top Z\widehat V,
\qquad
Q\in\R^{r_U\times r_V},
\quad Z\in\R^{K\times M},
\label{eq:lift}
\end{equation}
the product-space projector \(\cP=\cL\cL^\ast\), and the reduced ports \(\cG_r=\cL^\ast\mathscr G\cL\) and \(\cJ_0=\cL^\ast\mathscr J\cL\).
Since \(\ip{Q_1}{\cL^\ast\mathscr B\cL Q_2}_F=\ip{\cL Q_1}{\mathscr B\cL Q_2}_F\) for any ensemble operator \(\mathscr B\) and cores \(Q_1,Q_2\), the reduced ports inherit the algebra \eqref{eq:ambient_algebra} of the ambient ports: \(\cG_r\) is self-adjoint positive semidefinite and \(\cJ_0\) is skew-adjoint on \(\R^{r_U\times r_V}\).

On the fixed candidate, the reduced functionals \(E_r(Q)=\cE_W(\cL Q)\) and \(H_r(Q)=\cH_W(\cL Q)\) have the gradients \(\nabla E_r(Q)=\cL^\ast\Gamma_E(\cL Q)\) and \(g:=\nabla H_r(Q)=\cL^\ast\Gamma_H(\cL Q)\),
and a dissipative or Hamiltonian block is advanced by the \emph{structured field}, the reduced port applied to the reduced gradient,
\begin{equation}
f_{\rm str}^E
=
-\cG_r\nabla E_r(Q),
\qquad
f_{\rm str}^H
=
\cJ_{\rm red}\,g,
\label{eq:structured_field}
\end{equation}
where \(\cJ_{\rm red}\) is a skew-adjoint reduced operator; \(\cJ_{\rm red}=\cJ_0\) is admissible, and the corrected operator \(\cJ_{\rm MSC}\) is constructed in \Cref{sec:msc}.  Hence \(\ip{\nabla E_r}{f_{\rm str}^E}_F\le0\) and \(\ip{g}{f_{\rm str}^H}_F=0\): along the structured fields, \(E_r\) does not increase and \(H_r\) is conserved, for every core and every candidate space.  A residual block, which carries no generator, is advanced by the Galerkin projection \(\cL^\ast\cF_i(\cL Q)\).  We write \(f_i\) for the reduced field of block \(i\).

The entry state lies in the candidate space, so \(X=\cL Q_0\) with the \emph{entry core}
\begin{equation}
Q_0=\cL^\ast X=\widehat U^\top X\widehat V\in\R^{r_U\times r_V}.
\label{eq:entry_core}
\end{equation}
The finite-step solver that advances \(Q_0\mapsto Q_+\) over \(h_i\) is required to conserve \(H_r\) and not to increase \(E_r\), up to prescribed tolerances \({\rm tol}_H\) and \({\rm tol}_E\),
\begin{equation}
\begin{aligned}
	\bigl|H_r(Q_+) - H_r(Q_0)\bigr|&\le {\rm tol}_H
	&&\text{(Hamiltonian block)},\\
	E_r(Q_+)&\le E_r(Q_0)+{\rm tol}_E
	&&\text{(dissipative block)}.
\end{aligned}
	\label{eq:finite_step_contracts}
\end{equation}
The solvers used in the experiments (a projected Heun step with scalar correction, and average-vector-field (AVF) steps \cite{CelledoniEtAl2012}) are given in \Cref{app:finite_step_backend}.  The result is the candidate-space state \(X_+^{\rm cand}=\cL Q_+\).

\begin{remark}[Galerkin field]
\label{rem:ord}
The natural alternative is the Galerkin projection of the ambient typed field onto the candidate space, the \emph{Galerkin field}
\begin{equation}
f_{\rm ord}^E
=
-\cL^\ast\mathscr G\,\Gamma_E(X),
\qquad
f_{\rm ord}^H
=
\cL^\ast\mathscr J\,\Gamma_H(X),
\qquad X=\cL Q.
\label{eq:ordinary_projected_field}
\end{equation}
For a Hamiltonian block, it satisfies \(\ip{g}{f_{\rm ord}^H}_F = -\ip{(I-\cP)\Gamma_H}{\mathscr J\Gamma_H}_F\),
which vanishes if the candidate resolves the Hamiltonian gradient, \((I-\cP)\Gamma_H=0\).  The Galerkin field does not conserve \(H_r\) in general, so a solver that uses it satisfies \eqref{eq:finite_step_contracts} only through a scalar correction.  The structured field differs from the Galerkin field by the mismatch of \Cref{lem:mismatch}, which enters the one-step defect \eqref{eq:onestep_defect} through \(\eps_i^{\rm cot}\); the two are compared in \Cref{sec:burgers20}.
\end{remark}

\subsection{Recompression}
\label{sec:recompression}

The candidate-space state \(X_+^{\rm cand}\) is truncated before it is passed on.  Since \(\widehat U,\widehat V\) have orthonormal columns, the singular values of \(X_+^{\rm cand}\) are those of the core: with the thin SVD
\begin{equation}
	Q_+
	=
	P_Q\Sigma R_Q^\top,
	\qquad
	\Sigma
	=
	\diag(\sigma_1,\ldots,\sigma_{\widehat r}),
	\qquad
	\widehat r=\min(r_U,r_V),
	\label{eq:core_svd}
\end{equation}
the new rank \(r_+\) is the smallest integer in \([1,\widehat r]\) with
\begin{equation}
	\Bigl(
	\sum_{j>r_+}\sigma_j^2
	\Bigr)^{1/2}
	\le
	\eps_{\rm rank}
	:=
	\eps_{\rm abs}
	+
	C_{\rm rank}\,h_i^2\norm{\cF_i(X)}_F.
	\label{eq:rank_tolerance}
\end{equation}
Here \(\eps_{\rm abs}\ge0\) is an absolute floor and \(C_{\rm rank}>0\) a constant with units of inverse time, so that \(C_{\rm rank}h_i\) is the admissible loss relative to the block increment \(h_i\norm{\cF_i(X)}_F\).  The factors passed to the next block are
\begin{equation}
	U_+
	=
	\widehat U\,(P_Q)_{:,1:r_+},
	\qquad
	S_+
	=
	\Sigma_{1:r_+,1:r_+},
	\qquad
	V_+
	=
	\widehat V\,(R_Q)_{:,1:r_+}.
	\label{eq:truncated_factors}
\end{equation}
This completes the block map \(\mathcal B_i^{h_i}:(U,S,V)\mapsto(U_+,S_+,V_+)\).

\begin{lemma}[Truncation and functional defect]
\label{lem:trunc}
Let \(X_+=U_+S_+V_+^\top\) be given by \eqref{eq:rank_tolerance}--\eqref{eq:truncated_factors}.  Then
\begin{equation}
\norm{X_+-X_+^{\rm cand}}_F
=
\Bigl(\sum_{j>r_+}\sigma_j^2\Bigr)^{1/2}
\le
\eps_{\rm rank},
\label{eq:truncation_bound}
\end{equation}
and \(|\mathcal I(X_+)-\mathcal I(X_+^{\rm cand})|\le L_{\mathcal I}\,\eps_{\rm rank}\) for every functional \(\mathcal I:\R^{K\times M}\to\R\) that is Lipschitz with constant \(L_{\mathcal I}\) on a convex set containing \(X_+\) and \(X_+^{\rm cand}\).
\end{lemma}

\begin{proof}
Since \(\widehat UP_Q\) and \(\widehat VR_Q\) have orthonormal columns, \eqref{eq:core_svd} is a singular value decomposition of \(X_+^{\rm cand}\), and \(X_+\) is its rank-\(r_+\) truncation, which gives \eqref{eq:truncation_bound}.  The second claim is the Lipschitz inequality.
\end{proof}

Since \(\cH_W(X)=H_r(Q_0)\) and \(\cH_W(X_+^{\rm cand})=H_r(Q_+)\), and likewise for \(\cE_W\), the bounds \eqref{eq:finite_step_contracts} and \Cref{lem:trunc} give, for the state passed to the next block,
\begin{equation}
\bigl|\cH_W(X_{+})-\cH_W(X)\bigr|\le{\rm tol}_H+L_H\,\eps_{\rm rank},
\qquad
\cE_W(X_{+})\le\cE_W(X)+{\rm tol}_E+L_E\,\eps_{\rm rank},
\label{eq:structure_after_truncation}
\end{equation}
with \(L_H,L_E\) the Lipschitz constants of \(\cH_W\) and \(\cE_W\) on a convex set containing the states involved.  This establishes (P2).

\section{Hamiltonian blocks: cotangent enrichment and skew correction}
\label{sec:structure}

The candidate of \Cref{sec:candidate} is built to represent the block field \(\cF_i(X)\), not the generator gradient \(\Gamma(X)\).  The structured field \eqref{eq:structured_field} applies the reduced port to the projected gradient: it keeps the structure on every candidate, but discards the gradient component outside it, and can therefore differ substantially from the Galerkin field of \Cref{rem:ord}.  For a Hamiltonian block with a non-quadratic generator, this component need not be small, because the gradient is nonlinear in the state and the Poisson port acts on it in the physical index.  Hamiltonian blocks therefore perform two further operations at the entry state: the physical candidate is enlarged by directions of the Hamiltonian gradient (\Cref{sec:cotangent}), and the reduced Poisson port is corrected so that the structured field matches an energy-preserving projection of the Galerkin field (\Cref{sec:msc}).  Dissipative blocks need neither (\Cref{rem:dissipative}).

\subsection{Structured--Galerkin mismatch}
\label{sec:mismatch}

\begin{lemma}[Structured--Galerkin mismatch]
\label{lem:mismatch}
Let \(\mathscr B\in\{-\mathscr G,\mathscr J\}\) with gradient \(\Gamma\in\{\Gamma_E,\Gamma_H\}\), and let \(f_{\rm str}=\cL^\ast\mathscr B\cL\cL^\ast\Gamma\) and \(f_{\rm ord}=\cL^\ast\mathscr B\Gamma\) be the fields \eqref{eq:structured_field} with \(\cJ_{\rm red}=\cJ_0\) and \eqref{eq:ordinary_projected_field}.  Then
\begin{equation}
f_{\rm str}-f_{\rm ord}
=
-\cL^\ast\mathscr B\bigl[(I-\widehat U\widehat U^\top)\Gamma
+
\widehat U\widehat U^\top\Gamma(I-\widehat V\widehat V^\top)\bigr].
\label{eq:mismatch}
\end{equation}
\end{lemma}

\begin{proof}
\(f_{\rm str}-f_{\rm ord}=\cL^\ast\mathscr B(\cP-I)\Gamma\) and \(I-\cP=(I-\widehat U\widehat U^\top)(\cdot)+\widehat U\widehat U^\top(\cdot)(I-\widehat V\widehat V^\top)\).
\end{proof}

The two terms in \eqref{eq:mismatch} arise from the gradient components that are unresolved in the physical and in the stochastic index, respectively.  Left cotangent enrichment reduces the first; the minimum-norm skew correction (MSC) of \Cref{sec:msc} acts on what remains.

\begin{remark}[Dissipative blocks]
\label{rem:dissipative}
The dissipative blocks of \Cref{sec:training} need neither operation.  Up to the generator error, the diffusion gradient equals the state and lies in the candidate; the reaction port, a random scalar multiple of the identity, acts in the stochastic index only, so the first term of \eqref{eq:mismatch} vanishes.  For a non-quadratic energy with a metric port that acts in the physical index, the enrichment of \Cref{sec:cotangent} applies with \(\Gamma_E\) in place of \(\Gamma_H\).
\end{remark}

\subsection{Left cotangent enrichment}
\label{sec:cotangent}

Let \((\widehat U,\widehat V)\) be the candidate bases \eqref{eq:field_candidate}.  The \emph{left cotangent residual}
\begin{equation}
R_{\Gamma}
=
(I-\widehat U\widehat U^\top)\,
\Gamma_H(X)\,
\widehat V
\label{eq:left_cotangent_residual}
\end{equation}
is the part of the Hamiltonian gradient, restricted to the stochastic candidate, that the physical candidate does not represent.  Let \(\Phi_\Gamma\) collect its left singular vectors, ordered by decreasing singular value.  The physical candidate is enlarged by the first \(q_\Gamma\) of them, with \(q_\Gamma\) prescribed,
\begin{equation}
\widehat U
\;\leftarrow\;
\orth\!\bigl[
\widehat U,\,
\Phi_\Gamma(:,1:q_\Gamma)
\bigr],
\qquad
\widehat V\ \text{unchanged},
\label{eq:cotangent_enrichment}
\end{equation}
so that \(r_U\le 2r+q_F+q_\Gamma\).  All subsequent quantities of the block action, the lift \eqref{eq:lift}, the reduced port \(\cJ_0\), the core \eqref{eq:entry_core}, and the recompression, are formed with the enlarged \(\widehat U\).

\subsection{Minimum-norm skew correction}
\label{sec:msc}

After the enrichment, a mismatch remains, from the stochastic gradient residual in \eqref{eq:mismatch} and from physical directions that were not added.  The correction acts on the operator instead of the candidate: it replaces \(\cJ_0\) by a skew-adjoint operator \(\cJ_{\rm MSC}\) that, at the entry core \(Q_0\), maps the reduced gradient \(g=\nabla H_r(Q_0)\) to the projected target \(f_\star\) defined below. It is assembled once per block action and frozen during the substep.

Let \(\Pi\) be the orthogonal projector onto \(\Range(\cJ_0)=\Ker(\cJ_0)^\perp\), and let \(g_v=\Pi g\) and \(f_v=\Pi f_{\rm ord}^H\).  The elements of \(\Ker(\cJ_0)\) are the gradients of the Casimirs of the reduced Poisson port; the correction acts within \(\Range(\cJ_0)\) and preserves them (\Cref{prop:msc}(i)).  Set
\begin{equation}
f_\star=f_v-\alpha g_v,
\qquad
\alpha=
\frac{\ip{g_v}{f_v}_F}
{\norm{g_v}_F^2},
\qquad
d=f_\star-\cJ_0\,g.
\label{eq:visible_gf}
\end{equation}
Thus \(f_\star\) is the field closest to \(f_{\rm ord}^H\) among the fields \(f\in\Range(\cJ_0)\) with \(\ip{g}{f}_F=0\), that is, with \(H_r\) stationary along \(f\) at \(Q_0\).  Define
\begin{equation}
\Delta\cJ Z
=
d\,
\frac{\ip{g_v}{Z}_F}
{\norm{g_v}_F^2}
-
g_v\,
\frac{\ip{d}{Z}_F}
{\norm{g_v}_F^2},
\qquad
\cJ_{\rm MSC}
=
\cJ_0+\Delta\cJ,
\label{eq:msc}
\end{equation}
for \(g_v\neq0\).  If \(g_v=0\), then \(\cJ_0g=0\) and we set \(\Delta\cJ=0\).

\begin{proposition}[Minimum-norm skew correction]
\label{prop:msc}
Assume \(g_v\neq0\).  Then:
\begin{enumerate}[label=(\roman*)]
\item \(\Delta\cJ^\ast=-\Delta\cJ\), \(\rank\Delta\cJ\le2\), \(\Ker(\cJ_0)\subseteq\Ker(\Delta\cJ)\), and \(\Range(\Delta\cJ)\subseteq\Range(\cJ_0)\);
\item \(\cJ_{\rm MSC}\,g=f_\star\);
\item the correction has Hilbert--Schmidt norm
\[
\norm{\Delta\cJ}_{\rm HS}
=
\sqrt2\,\frac{\norm{d}_F}{\norm{g_v}_F}
\le
\sqrt2\,\frac{\norm{\cJ_0\,g-f_{\rm ord}^H}_F}{\norm{g_v}_F},
\]
which is minimal among all skew-adjoint operators \(\mathcal A\) on \(\R^{r_U\times r_V}\) with \(\mathcal A g_v=d\) \cite{MackeyMackeyTisseur2008};
\item with \(\norm{\mathscr J}\) the operator norm induced by the Frobenius norm and \(X=\cL Q_0\),
\begin{equation}
\begin{aligned}
\norm{f_\star-f_{\rm ord}^H}_F
&\le \norm{\cJ_0\,g-f_{\rm ord}^H}_F\\
&\le \norm{\mathscr J}\,\norm{(I-\cP)\Gamma_H(X)}_F.
\end{aligned}
\label{eq:msc_entry_bound}
\end{equation}
\end{enumerate}
\end{proposition}

The proof is given in \Cref{app:proofs}.  By (iii), the correction is small when the uncorrected mismatch, which the enrichment of \Cref{sec:cotangent} reduces, is small relative to \(g_v\).  By (iv), the corrected field differs from the Galerkin field only through the gradient component that the candidate does not resolve, and no more than the uncorrected field does; the change of the mismatch along the substep enters \(\eps_i^{\rm cot}\) in \Cref{sec:errorcomplexity}.  \Cref{alg:dystoch_strang} summarizes one macro-step with all operations of Sections~\ref{sec:dynamic} and~\ref{sec:structure}.

\begin{algorithm}[t]
	\caption{One macro-step of Stochastic-LegONet}
	\label{alg:dystoch_strang}
	\begin{algorithmic}[1]
		\Require Retained factors \((U,S,V)\), macro-step \(h\), block order \(1,\ldots,N_{\rm blk}\).
		\For{each block action \((i,h_i)\) of the Strang composition \eqref{eq:general_composition}, in order}
		\State Form the candidate bases \((\widehat U,\widehat V)\) by \eqref{eq:field_candidate}, from the Euler predictors of \eqref{eq:bug_predictors} and the paired directions \eqref{eq:residual_lowrank}.
		\State If \(i\) is Hamiltonian, enlarge \(\widehat U\) by \eqref{eq:cotangent_enrichment}.
		\State Form the entry core \(Q_0\) by \eqref{eq:entry_core}.
		\State Select the reduced field: the structured field \eqref{eq:structured_field} for a dissipative or Hamiltonian block, with \(\cJ_{\rm red}=\cJ_{\rm MSC}\) of \eqref{eq:msc} assembled at \(Q_0\) if \(i\) is Hamiltonian; the Galerkin projection for a residual block.
		\State Advance \(Q_0\mapsto Q_+\) over \(h_i\) with this field, subject to \eqref{eq:finite_step_contracts}.
		\State Truncate: core SVD \eqref{eq:core_svd}, rank \(r_+\) by \eqref{eq:rank_tolerance}, factors \eqref{eq:truncated_factors}; \((U,S,V)\gets(U_+,S_+,V_+)\).
		\EndFor
		\State \Return \((U,S,V)\).
	\end{algorithmic}
\end{algorithm}

\section{Error analysis and computational complexity}
\label{sec:errorcomplexity}

\subsection{One-step defect and finite-horizon error}

\Cref{lem:onestep} bounds the one-step defect of a block map by five contributions: block approximation error, field closure, structured--Galerkin mismatch, reduced time integration, and recompression.  For \(R>0\), let
\[
D
=
\bigl\{
Z\in\R^{K\times M}:\
\norm{Z_{:s}}_2\le R\sqrt{w_s},\quad s=1,\ldots,M
\bigr\},
\]
the convex set of ensembles whose realizations \(Z_{:s}/\sqrt{w_s}\) are bounded by \(R\).  We assume that all exact and numerical trajectories in the analysis remain in \(D\).  On \(D\), the Lipschitz constants of \(\cF_i\), \(\cE_W\), and \(\cH_W\) in the Frobenius norm are bounded by those of the samplewise maps on the ball of radius \(R\), independently of \(M\).  For block \(i\) with candidate bases \((\widehat U,\widehat V)\), \(\cP=\cL\cL^\ast\), and entry core \(Q_0=\cL^\ast X\), assume:
\begin{enumerate}[label=(A\arabic*),leftmargin=2.8em]
\item the exact block \(\cF_i\) and the implemented block \(\cF_i^\theta\) are Lipschitz on \(D\) with constant \(L_i\);
\item \(\sup_D\norm{\cF_i^\theta-\cF_i}_F\le\eps_i^{\rm phys}\), where \(\cF_i^\theta\) includes any generator and coefficient approximations;
\item \(q(\tau)\) solves \(\dot q=f_i(q)\), \(q(0)=Q_0\), on \([0,h_i]\), where \(f_i\) is the reduced field of \Cref{sec:time}.  We write \(f_i(Q)=\cL^\ast\cF_i^\theta(\cL Q)+m_i(Q)\): the first term is the Galerkin projection of the implemented block, and \(m_i\) is the structured field \eqref{eq:structured_field} minus the Galerkin field \eqref{eq:ordinary_projected_field} for dissipative and Hamiltonian blocks, and zero for residual blocks;
\item the finite-step solver has order \(p\ge1\) (\(p=2\) for the solvers of \Cref{app:finite_step_backend}): \(\norm{Q_+-q(h_i)}_F\le C_{\rm int}h_i^{p+1}\) with a constant \(C_{\rm int}\) independent of \(h\);
\item along the reduced path, the field-closure and mismatch defects are bounded:
\(\sup_\tau\norm{(I-\cP)\cF_i^\theta(\cL q(\tau))}_F\le\eps_i^{\rm field}\) and
\(\sup_\tau\norm{m_i(q(\tau))}_F\le\eps_i^{\rm cot}\).
\end{enumerate}

\begin{lemma}[One-step defect]
\label{lem:onestep}
Under (A1)--(A5),
\begin{equation}
\norm{\mathcal B_i^{h_i}(X)-\varphi_i^{h_i}(X)}_F
\le
\eps_{\rm rank}
+
C_{\rm int}h_i^{p+1}
+
h_i e^{L_ih_i}\,\eps_i,
\qquad
\eps_i:=\eps_i^{\rm phys}+\eps_i^{\rm field}+\eps_i^{\rm cot}.
\label{eq:onestep_defect}
\end{equation}
\end{lemma}

The block defect \(\eps_i\) collects the block approximation, field-closure, and mismatch defects of (A2) and (A5).

\begin{theorem}[Finite-horizon error]
\label{thm:error}
Let \(X(t)\) solve \eqref{eq:ensemble_mde}, let \(\widetilde X_n\) be generated by \(\widetilde\cS_h\) with \(Nh=T\), and let \(\varphi^h\) be the exact flow of \eqref{eq:ensemble_mde} over one macro-step.  Assume (A1)--(A5) for every block and \(\norm{\cS_h(Y)-\varphi^h(Y)}_F\le C_{\rm split}h^3\) on \(D\), and let \(L=\sum_iL_i\).  Then
\begin{equation}
\begin{aligned}
\norm{\widetilde X_N-X(T)}_F
\le
e^{LT}\Bigl[\,
&\norm{\widetilde X_0-X(0)}_F
+
C_{\rm split}Th^2
\\
&+
(2N_{\rm blk}-1)\,Te^{Lh}
\max_{n,i}\Bigl(
\frac{\eps_{{\rm rank},i,n}}{h}
+
C_{\rm int}h^{p}
+
e^{Lh}\eps_{i}
\Bigr)
\Bigr].
\end{aligned}
\label{eq:global_error}
\end{equation}
\end{theorem}

The assumption on \(\cS_h\) is the local error of the Strang composition for sufficiently smooth block fields \cite{HairerLubichWanner2006}.  Here \(\eps_{{\rm rank},i,n}\) is the tolerance \eqref{eq:rank_tolerance} of block \(i\) in macro-step \(n\), so that \(\eps_{{\rm rank},i,n}/h\le\eps_{\rm abs}/h+C_{\rm rank}h\sup_D\norm{\cF_i^\theta}_F\).  For \(\eps_{\rm abs}=O(h^2)\), the bound therefore takes the form
\[
\norm{\widetilde X_N-X(T)}_F
\le
C\Bigl(\norm{\widetilde X_0-X(0)}_F+h+\max_i\eps_i\Bigr),
\]
with \(C\) independent of \(h\): the error is first order in \(h\), up to the block defects, which enter without a factor of \(h\).  The bound compares the compressed ensemble with the exact ensemble on the same \(M\) samples; the quadrature error of the sample rule is independent of the compression and is not included.  Proofs are given in \Cref{app:proofs}.

\begin{remark}[Order in \(h\)]
\label{rem:order}
The first-order dependence on \(h\) has three sources.  The recompression term is \(O(h)\) because the tolerance \eqref{eq:rank_tolerance} scales as \(h^2\).  The field-closure and mismatch defects have \(O(h)\) parts because the candidate and \(\cJ_{\rm MSC}\) are built at the entry state.  By (A1), (A5) holds with
\[
\eps_i^{\rm field}=\norm{(I-\cP)\cF_i^\theta(X)}_F+L_ih_i\sup_\tau\norm{f_i(q(\tau))}_F ,
\]
where, for the direct SVD, the first term is bounded by the discarded tail of the paired normal residual \eqref{eq:residual_lowrank}, which stays below the acceptance fraction of \(\norm{R_{\perp,i}}_F\) unless the cap \(q_F^{\max}\) binds.  For a Hamiltonian block, \(\norm{m_i(Q_0)}_F\le\norm{\mathscr J}\norm{(I-\cP)\Gamma_H(X)}_F\) by \Cref{prop:msc}(ii), (iv) if \(g_v\neq0\), and by \Cref{lem:mismatch} otherwise, while \(\norm{m_i(q(\tau))-m_i(Q_0)}_F=O(\tau)\) since \(\cJ_{\rm MSC}\) is frozen and \(\Gamma_H\) is Lipschitz.  The tail, the block approximation error \(\eps_i^{\rm phys}\), and \(m_i(Q_0)\) do not depend on \(h\) and set the level below which refining \(h\) does not reduce the error.
\end{remark}

\subsection{Storage and work}
\label{sec:cost}

The method targets ensembles that are compressible, \(r\ll\min(K,M)\), and blocks that can be evaluated on the factors.  The first property reduces storage, the second reduces work.

\emph{Storage.}  The retained state requires \(Kr+Mr+r^2\) scalars, against \(KM\) for the full ensemble, a storage ratio of
\begin{equation}
C_{\rm store}(r;K,M)
=
\frac{KM}{Kr+Mr+r^2}.
\label{eq:cstore}
\end{equation}

\emph{Work.}  The construction of \Cref{sec:dynamic,sec:structure} and the bounds above hold for any generator and port; the work depends on how a block is evaluated on the low-rank state.  A block is evaluated exactly on the factors under two conditions.

First, the port is \emph{separable}, \(\mathscr BZ=BZ\Lambda\) with a fixed spatial operator \(B\) and a diagonal \(\Lambda=\diag(c(\bmxi^{(1)}),\ldots,c(\bmxi^{(M)}))\).  Then \(\mathscr B\cL Q=(B\widehat U)Q(\Lambda\widehat V)^\top\), and the spatial operator is applied to \(r_U\) columns.  A port that depends linearly on a coefficient field takes this form, as a sum of separable terms, once the realized field is expanded in spatial modes, for example by proper orthogonal decomposition.  A separable Poisson port has the reduced form \(\cJ_0Q=(\widehat U^\top B\widehat U)\,Q\,(\widehat V^\top\Lambda\widehat V)\); when \(\widehat V^\top\Lambda\widehat V\) is nonsingular, \(\Ker(\cJ_0)\) and the projector \(\Pi\) of \Cref{sec:msc} are determined by the numerical kernel of the \(r_U\times r_U\) matrix \(\widehat U^\top B\widehat U\).

Second, the generator is polynomial, which covers conservation laws with polynomial flux and gradient flows with polynomial potential.  Every realization of the entry state \(X=USV^\top\) is a combination \(\ba_s=\sum_{j=1}^{r}b_{sj}u_j\) of the columns \(u_j\) of \(U\), with coefficients \(b_{sj}=(VS^\top)_{sj}/\sqrt{w_s}\).  A polynomial gradient is then a sum of products of the \(u_j\) weighted by products of the \(b_{sj}\), and, with a separable port, the block field is a sum of \(n_F\) pairs of one spatial and one stochastic vector, \(\cF_i(X)=\sum_{\ell=1}^{n_F}y_\ell z_\ell^\top\) with \(y_\ell\in\R^K\) and \(z_\ell\in\R^M\), and is kept in this factored form.  Each separable term of the port contributes one pair for every distinct product of the \(u_j\) in the gradient, so that \(n_F\) depends on \(r\) and on the degree of the generator, but not on \(K\) or \(M\): \(n_F=(r_\kappa+1)\,r\) for a quadratic energy with a port of \(r_\kappa+1\) separable terms, \(r(r+1)/2\) for a cubic Hamiltonian, and \(r+\binom{r+2}{3}\) for a quartic energy with a quadratic term.  The reduced functionals \(E_r\) and \(H_r\) and their gradients follow from moment tensors of the candidate bases.  The \(M\)-dependent work of a block action consists of contractions with the stochastic vectors and of one stochastic moment tensor per separable term, whose order is the degree of the generator: \(O((r_\kappa+1)Mr_V^2)\), \(O(Mr_V^3)\), and \(O(Mr_V^4)\) in these three cases.

\emph{Summary.}  For fixed ranks, storage and work grow with \(K+M\), where the full ensemble grows with \(KM\).  Storage is \(O((K+M)\,r)\) for the retained state and \(O((K+M)(r_U+r_V+n_F))\) within a block action.  Forming the factored block field at the entry state applies the spatial operators to \(n_F\) factor columns, against \(M\) realization columns in a full-ensemble block evaluation. The remaining work of a block action is linear in \(K+M\), with a constant that is polynomial in the ranks.  The method therefore gains when \(r,q_F,q_\Gamma\ll\min(K,M)\), \(n_F\ll M\), and the stochastic contractions cost less per sample than one full block evaluation.

\section{Numerical experiments}
\label{sec:numerics}

The experiments test the properties (P1)--(P3) of \Cref{sec:problem} and the cost
model of \Cref{sec:cost}.  The heterogeneous Allen--Cahn problem
(\Cref{sec:allencahn}) measures the scaling of wall time and memory with the
sample size and the error over an extended rollout.  The Burgers problem
(\Cref{sec:burgers20}) tests the Hamiltonian operations of \Cref{sec:structure}
through local diagnostics, ablations, and blockwise tests.  The mixed-law ADR
problem (\Cref{sec:adr60_mixedlaw}) reuses the learned generators in a coupled
composition and tracks the retained rank as log-diffusivity modes are activated.
Each benchmark ends with a rollout comparison of Stochastic-LegONet with the full ensemble and with
autonomous rollouts of FNO~\cite{LiEtAl2021FNO} and
DeepONet~\cite{LuEtAl2021DeepONet} models trained separately for each PDE
on full-ensemble trajectories over an initial supervision interval
(\Cref{app:baselines}); Stochastic-LegONet uses no trajectory data.

\subsection{Setup}
\label{sec:training}

\emph{Discretization and parameters.}
All problems are posed on \(\Omega=[0,2\pi)^2\) with periodic
boundary conditions. Following LegONet~\cite{ZhangWangLin2026LegONet},
we retain the Fourier modes \(|k_x|,|k_y|\le21\), the \(2/3\)-rule cutoff on
the \(64^2\) grid, giving \(K=1849\) real coefficients.
The coefficient vector \(\ba\) is an isometric real packing of these modes, so
Euclidean norms and gradients in \(\ba\) are \(L^2(\Omega)\) norms and gradients, up to
a fixed scaling.
Nonlinear terms are evaluated pseudospectrally
on \(64^2\) collocation grids for Allen--Cahn and Burgers and a
\(96^2\) grid for ADR, then projected onto the retained Fourier band.
Stochastic-LegONet and the
full-ensemble references use the macro-step \(h=2\times10^{-3}\).
Random inputs are sampled using scrambled Sobol sequences with
equal weights \(w_s=1/M\). The recompression tolerance \eqref{eq:rank_tolerance} uses
\(\eps_{\rm abs}=10^{-10}\) and \(C_{\rm rank}=25\).
Paired enrichment adds at most \(q_F^{\max}=8\) direction pairs;
cotangent enrichment adds \(q_\Gamma=2\) directions.
The remaining implementation parameters and the finite-step solvers are given in
\Cref{app:numerical_implementation}.

\emph{Blocks.}
Following LegONet~\cite{ZhangWangLin2026LegONet}, one frozen diffusion
generator is reused across all three benchmarks, and one frozen transport
Hamiltonian across Burgers and ADR. Reaction and additive forcing are
analytic.

The diffusion block is a dissipative block with a structured quadratic generator,
\begin{equation}
E_D^\theta(\ba)=\frac12\ba^\top C_\theta\ba,
\qquad
F_D^\theta(\ba;\kappa)=-G[\kappa]\nabla_{\ba} E_D^\theta(\ba),
\label{eq:learned_diffusion_generator}
\end{equation}
where \(C_\theta\succ0\) is learned and
\(G[\kappa]\) is the pseudospectral representation of
\(-\nabla\!\cdot(\kappa\nabla\,\cdot)\).
The transport blocks are Hamiltonian blocks that share one learned generator \(H_B^\theta\),
\begin{equation}
F_{H_i}^{\theta}(\ba)=c_iJ_i\nabla_{\ba}H_B^{\theta}(\ba),
\quad i\in\{x,y\},
\label{eq:learned_burgers_hamiltonian}
\end{equation}
where \(H_B^\theta\) is a cubic functional of the spectrally filtered field (\Cref{app:block_training}).
Here \(J_x\) and \(J_y\) are the skew-symmetric matrices of \(-\partial_x\) and
\(-\partial_y\) on the retained Fourier band, and \(c_i=c_i(\bmxi)\), so the Poisson
port of \eqref{eq:legonet_typed} is \(c_i(\bmxi)J_i\).
The reaction block is analytic, with \(G_R[\lambda]=\lambda I\) and, on the collocation grid \(\mathcal T\),
\[
E_{R}(\ba)
=\sum_{\bx\in\mathcal T}
\left(\frac14 u(\ba)_{\bx}^{4}-\frac12 u(\ba)_{\bx}^{2}\right),
\qquad
F_R(\ba;\lambda)=-\lambda\nabla_{\ba} E_{R}(\ba),
\]
where \(u(\ba)_{\bx}\) is the value at \(\bx\) of the field with coefficient vector \(\ba\).

Both learned generators are trained once as in \cite{ZhangWangLin2026LegONet}, on smooth spectral-prior states and
without benchmark trajectories. On independent test sets, the diffusion block has a relative operator error
of \(1.32\times10^{-7}\), and the predicted transport fields have a normalized
root-mean-square error of \(0.139\%\); architectures and training settings are given in
\Cref{app:block_training}.

For Allen--Cahn and ADR, the diffusivity entering \(G[\kappa]\) is
approximated by
\(\kappa(\bx,\bmxi^{(s)})
\approx\sum_{\ell=0}^{r_\kappa}c_{s\ell}\psi_\ell(\bx)\),
with mean field \(\psi_0\) and \(r_\kappa\) proper orthogonal decomposition (POD) modes, which gives the separable
diffusion port of \Cref{sec:cost}.
The relative ensemble Frobenius reconstruction errors are
\(2.21\times10^{-5}\) for Allen--Cahn with \(r_\kappa=128\) and
\(3.56\times10^{-5}\) for ADR with \(r_\kappa=256\) (\Cref{app:block_training}).

\emph{Reference.}
The reference directly propagates the full \(K\times M\) ensemble
using analytic generators and realized diffusivity fields, with the same
samples, macro-step, Strang composition, and block integrators as Stochastic-LegONet. The
reported errors measure the effect of low-rank propagation, learned generators, and, for
Allen--Cahn and ADR, the POD diffusivity.

\emph{Evaluation metrics.}
All methods are evaluated on the same \(M\) samples.
For a predicted ensemble \(X\) and the reference \(X_{\rm ref}\), the state error
\(e_{\rm state}(t)=\norm{X(t)-X_{\rm ref}(t)}_F/\norm{X_{\rm ref}(t)}_F\) is the
relative error in the weighted ensemble \(L^2(\Omega)\) norm, the norm of
\Cref{thm:error}.
The moment errors \(e_{\rm mean}\) and \(e_{\rm var}\) are the relative
\(L^2(\Omega)\) errors against the reference empirical mean and pointwise
variance.
Distributional accuracy is measured for the mean-square amplitude
\((2|\Omega|)^{-1}\int_\Omega u^2\,\mathrm d\bx\) by
\(\widetilde W_1\), the 1-Wasserstein distance between its predicted and reference
empirical laws divided by its reference standard deviation.
The retained ranks \(r_+\) returned by all block actions of a rollout are summarized by
their median \(r_{50}\), 95th percentile \(r_{95}\), and maximum \(r_{\max}\);
\(r(T)\) is the final retained rank.

Propagation wall times are medians of three repetitions on one NVIDIA Quadro RTX 8000
GPU with 48~GB of memory. In the three rollout comparisons, full-ensemble samples are advanced in sequential
partitions, with macro-step wall times summed over all partitions.
Speedups and error ratios are computed from unrounded values.

\subsection{Benchmark I: Heterogeneous Allen--Cahn}
\label{sec:allencahn}

We consider the heterogeneous stochastic Allen--Cahn equation
\begin{equation}
u_t=\nabla\!\cdot\!\bigl(\kappa(\bx,\bmxi)\nabla u\bigr)
+\lambda(\bmxi)(u-u^3),
\label{eq:ac_pde}
\end{equation}
where \(\bmxi=(\xi_1,\ldots,\xi_{57})\) is uniformly distributed on
\(\Xi=[-1,1]^{57}\).
Let \(\bk_1,\ldots,\bk_{28}\) be the first 28 nonzero
integer wave vectors in \(k_x>0\) or \((k_x=0,k_y>0)\), ordered by
\((|\bk|^2,k_x,k_y)\). We set
\begin{equation}
\begin{aligned}
g_\kappa(\bx,\bmxi)
&=\frac{1}{Z_\kappa}\sum_{j=1}^{28}\nu_j
\left[\xi_{2j-1}\cos(\bk_j\cdot\bx)
+\xi_{2j}\sin(\bk_j\cdot\bx)\right],\\
\kappa(\bx,\bmxi)
&=5\times10^{-3}\exp\!\bigl(0.6\,g_\kappa(\bx,\bmxi)\bigr),
\end{aligned}
\label{eq:ac_diffusivity}
\end{equation}
with \(\nu_j=(1+|\bk_j|^2)^{-2}\) and
\(Z_\kappa=\sum_{j=1}^{28}\nu_j\), and
\(\lambda(\bmxi)=0.80+0.20\,\xi_{57}>0\).

All realizations share the deterministic initial state
\(u_0(x,y)=0.35\cos x+0.30\sin y+0.20\cos(x-y)+0.10\sin(2x+y)\),
so the initial ensemble has rank \(1\). The blocks are ordered as reaction,
diffusion, so that the composition \eqref{eq:general_composition} is
\(\mathcal B_R^{h/2}\circ\mathcal B_D^{h}\circ\mathcal B_R^{h/2}\); both blocks are
advanced by AVF steps (\Cref{app:finite_step_backend}).

\subsubsection{Rank adaptation and sample-size scaling}
\begin{figure*}[t]
\centering
\includegraphics[width=0.9\textwidth]{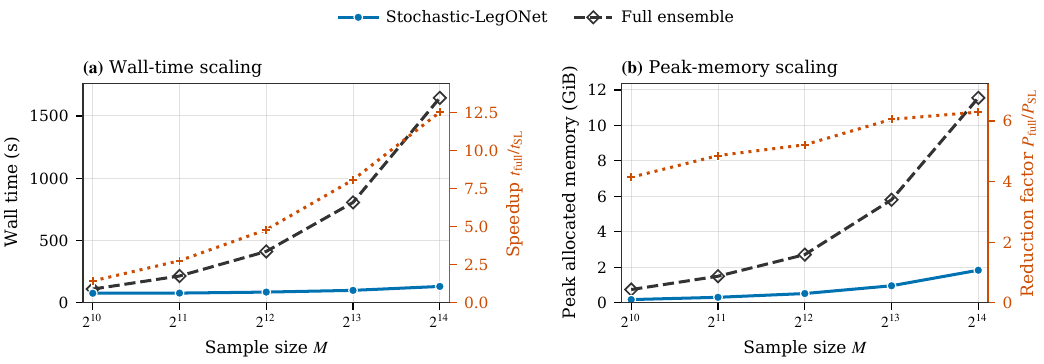}
\caption{Allen--Cahn sample-size scaling to \(T=1\).
The left axes give (a) propagation wall time [s] and (b) total peak allocated GPU
memory [GiB] for Stochastic-LegONet and the full ensemble. Orange dotted curves with plus markers use
the right axes: (a) speedup \(t_{\rm full}/t_{\rm SL}\) and (b) peak-memory reduction
factor \(P_{\rm full}/P_{\rm SL}\).}
\label{fig:ac_m_scaling}
\end{figure*}

We first test the cost model of \Cref{sec:cost}.
Five runs use \(M=2^{10},\ldots,2^{14}\) samples taken from nested,
equally weighted prefixes of one scrambled Sobol sequence. With the physical
discretization fixed, Stochastic-LegONet and the full ensemble take 500
macro-steps to \(T=1\).
The full-ensemble scaling runs use no sample partitioning.
\Cref{fig:ac_m_scaling} shows that, as \(M\) grows by a factor of \(16\),
full-ensemble time grows nearly linearly,
by a factor of \(15.0\), while Stochastic-LegONet time increases by a
factor of \(1.71\). The speedup increases from \(1.44\times\) to
\(12.5\times\), and the peak-memory reduction factor from
\(4.14\times\) to \(6.30\times\).
The runtime gain comes from the factored block evaluation of \Cref{sec:cost}: with
\(r_\kappa+1=129\) separable terms and entry rank \(r=2\), the diffusion block field has
\(n_F=258\) factor columns for every \(M\).

The retained rank does not depend on \(M\): in all five runs, it is \(7\) after
each diffusion action and \(2\) after each reaction action, so that
\(r(T)/r_{50}/r_{95}/r_{\max}=2/2/7/7\).  The tolerance \(\eps_{\rm rank}\) of
\eqref{eq:rank_tolerance} grows with \(h_i^2\norm{\cF_i(X)}_F\) and is therefore
local to the block.  The diffusion action retains new directions captured by
the candidate construction \eqref{eq:field_candidate}, increasing the rank from
\(2\) to \(7\).  The
reaction field is larger, so the reaction action accepts a larger tail and removes
them again.

Removing these directions adds almost no error beyond that of the best
rank-\(2\) approximation: the terminal state error is
\(1.53\times10^{-3}\) in all five runs and, for \(M=1024\), is at most \(2.0\%\)
above the error of the reference truncated to rank \(2\).
The error is therefore set by the retained rank; the error of the learned
generator is negligible, since, in the full ensemble, the learned generator changes the
solution by a relative \(2.34\times10^{-9}\).

\subsubsection{Rollout}
The second test examines accuracy and stability over a long horizon.
Using the same frozen blocks, we extend the evaluation to \(T=5\) at
\(M=2^{17}\). The supervision interval of the neural baselines is \(0\le t\le1\);
all methods evolve autonomously
from the same initial state.

\begin{figure}[t]
\centering
\includegraphics[width=\textwidth]{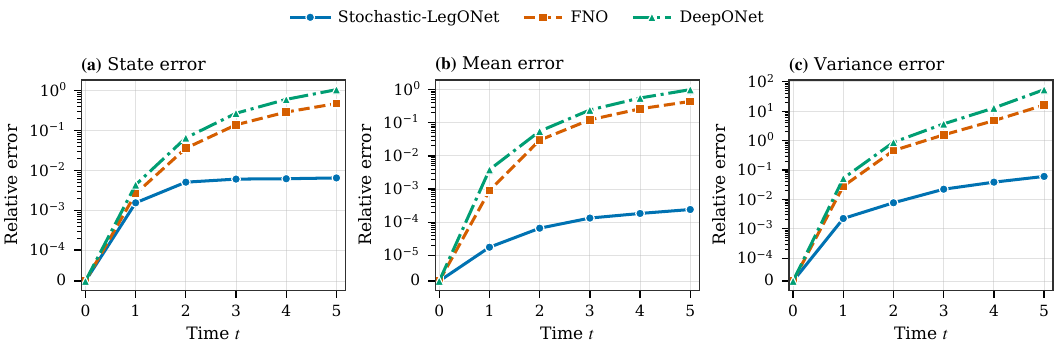}
\caption{Allen--Cahn, \(M=2^{17}\): relative errors in the state, empirical
mean, and pointwise variance over \(0\le t\le5\).
The relative variance error is undefined at deterministic initialization; a zero marker is displayed for visualization only.}
\label{fig:ac_rollout}
\end{figure}

\Cref{fig:ac_rollout} shows the three errors over time.
Stochastic-LegONet has the lowest errors in all three quantities both at \(t=1\),
the end of the supervision interval, and at \(T=5\)
(\Cref{tab:ac_rollout}). Its
state error then approaches a plateau and remains stable up to \(T=5\), where it is
\(6.45\times10^{-3}\), while the FNO and DeepONet errors continue to grow in
all three quantities beyond \(t=1\). At \(T=5\), the mean and variance errors
of Stochastic-LegONet are more than
three and two orders of magnitude smaller, respectively, than those of
either neural baseline (\Cref{tab:ac_rollout}).
This accuracy is reached with retained ranks \(r_{50}=7\) and
\(r_{95}=r(T)=8\), a storage ratio \(C_{\rm store}\approx228\) at the final rank by
\eqref{eq:cstore}.

\begin{table}[t]
\centering
\caption{Allen--Cahn, \(M=2^{17}\), \(T=5\): errors at \(t=1\), the end of the supervision interval of the neural baselines, and at \(t=T\). Bold marks the lowest error in each column.}
\label{tab:ac_rollout}
\small\setlength{\tabcolsep}{3.5pt}
\begin{adjustbox}{max width=0.90\linewidth}
\begin{tabular}{@{}lcccccc@{}}
\toprule
& \multicolumn{3}{c}{\(t=1\)} & \multicolumn{3}{c}{\(t=5\)}\\
\cmidrule(lr){2-4}\cmidrule(lr){5-7}
Method & \(e_{\rm state}\) & \(e_{\rm mean}\) & \(e_{\rm var}\)
& \(e_{\rm state}\) & \(e_{\rm mean}\) & \(e_{\rm var}\)\\
\midrule
Stochastic-LegONet & \(\mathbf{1.53\times10^{-3}}\) & \(\mathbf{1.75\times10^{-5}}\) & \(\mathbf{2.24\times10^{-3}}\) & \(\mathbf{6.45\times10^{-3}}\) & \(\mathbf{2.41\times10^{-4}}\) & \(\mathbf{6.06\times10^{-2}}\)\\
FNO & \(2.60\times10^{-3}\) & \(8.96\times10^{-4}\) & \(2.82\times10^{-2}\) & \(4.74\times10^{-1}\) & \(4.41\times10^{-1}\) & \(1.62\times10^{1}\)\\
DeepONet & \(4.34\times10^{-3}\) & \(3.84\times10^{-3}\) & \(5.22\times10^{-2}\) & \(1.06\) & \(1.00\) & \(5.43\times10^{1}\)\\
\bottomrule
\end{tabular}
\end{adjustbox}
\end{table}

Stochastic-LegONet is \(19.2\times\) faster than the full ensemble and
\(2.96\times\) faster than FNO (\Cref{tab:ac_timing}). DeepONet is fastest,
with terminal state error above \(100\%\).

\begin{table}[t]
\centering
\caption{Allen--Cahn, \(M=2^{17}\), \(T=5\): propagation wall times,
excluding training. \(N_{\rm upd}\) is the number of updates,
and \(t_{\rm upd}=t_{\rm tot}/N_{\rm upd}\).}
\label{tab:ac_timing}
\small\setlength{\tabcolsep}{6pt}
\begin{tabular}{@{}lrcc@{}}
\toprule
Method & \(N_{\rm upd}\) & \(t_{\rm tot}\) [s] & \(t_{\rm upd}\) [s]\\
\midrule
Stochastic-LegONet & 2500 & \(3.36\times10^3\) & 1.34\\
Full ensemble & 2500 & \(6.46\times10^4\) & 25.9\\
FNO & 500 & \(9.94\times10^3\) & 19.9\\
DeepONet & 500 & \(4.53\times10^2\) & 0.905\\
\bottomrule
\end{tabular}
\end{table}

\begin{figure*}[t]
\centering
\includegraphics[width=0.85\textwidth]
{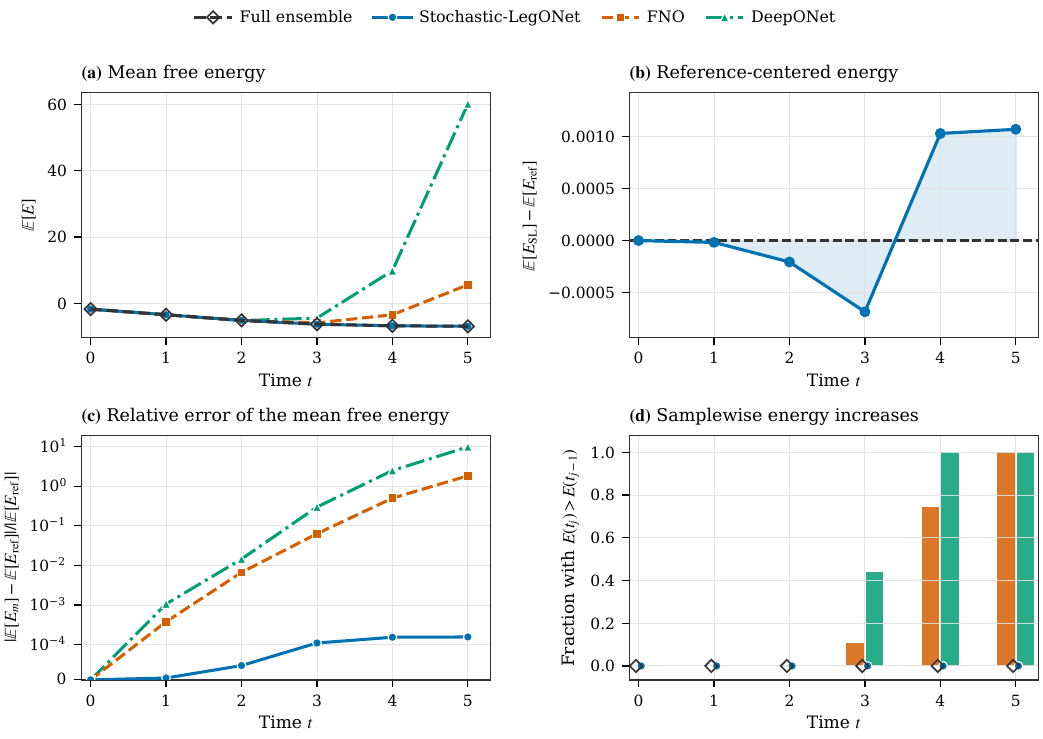}
\caption{Allen--Cahn free energy on the common \(M=2^{17}\) samples over
	\(0\le t\le5\). In the axis labels, \(E\) stands for \(\mathcal E_{\rm AC}\), \(\mathbb E\)
	for the empirical mean, and the subscripts \(m\), \({\rm SL}\), and \({\rm ref}\) for a method, Stochastic-LegONet, and
	the full ensemble.
	(a) Empirical mean of \(\mathcal E_{\rm AC}\) over the samples.
	(b) Difference between the Stochastic-LegONet and full-ensemble means.
		(c) Relative errors in the empirical-mean energy against the full ensemble.
		(d) Fraction of samples with \(E(t_j)>E(t_{j-1})\), plotted at \(t_j=j\) for
		\(j=1,\ldots,5\); zero for the full ensemble and Stochastic-LegONet.}
\label{fig:ac_free_energy}
\end{figure*}

A further test concerns the physical free energy.  Equation \eqref{eq:ac_pde} is
the \(L^2(\Omega)\) gradient flow of
\[
\mathcal E_{\rm AC}(u;\kappa,\lambda)
=
\int_\Omega
\left[
\frac12\kappa|\nabla u|^2
+\lambda\left(\frac14u^4-\frac12u^2\right)
\right]\mathrm d\bx,
\]
which decreases along every exact trajectory.  The method does not enforce this
decay, since each block dissipates only its own generator (P2), so the free energy,
evaluated at \(t=0,1,\ldots,5\) on the collocation grid \(\mathcal T\), tests the
composed dynamics.
\Cref{fig:ac_free_energy}(a) shows that the expected free energy of
Stochastic-LegONet follows that of the full ensemble over the whole rollout; their
difference changes sign (panel~(b)) and stays below \(1.56\times10^{-4}\) in relative
size (panel~(c)).  In both methods, the free energy decreases in every sample over
each of the five saved intervals (panel~(d)).  The expected energies of FNO and
DeepONet instead turn upward during the extrapolation and reach \(5.64\) and
\(60.1\) at \(T=5\), against \(-6.840\) for the full ensemble and \(-6.839\) for
Stochastic-LegONet, and the fraction of their samples with increasing free energy
grows from the third interval on.

\begin{figure}[!htbp]
\centering
\includegraphics[width=0.7\textwidth]{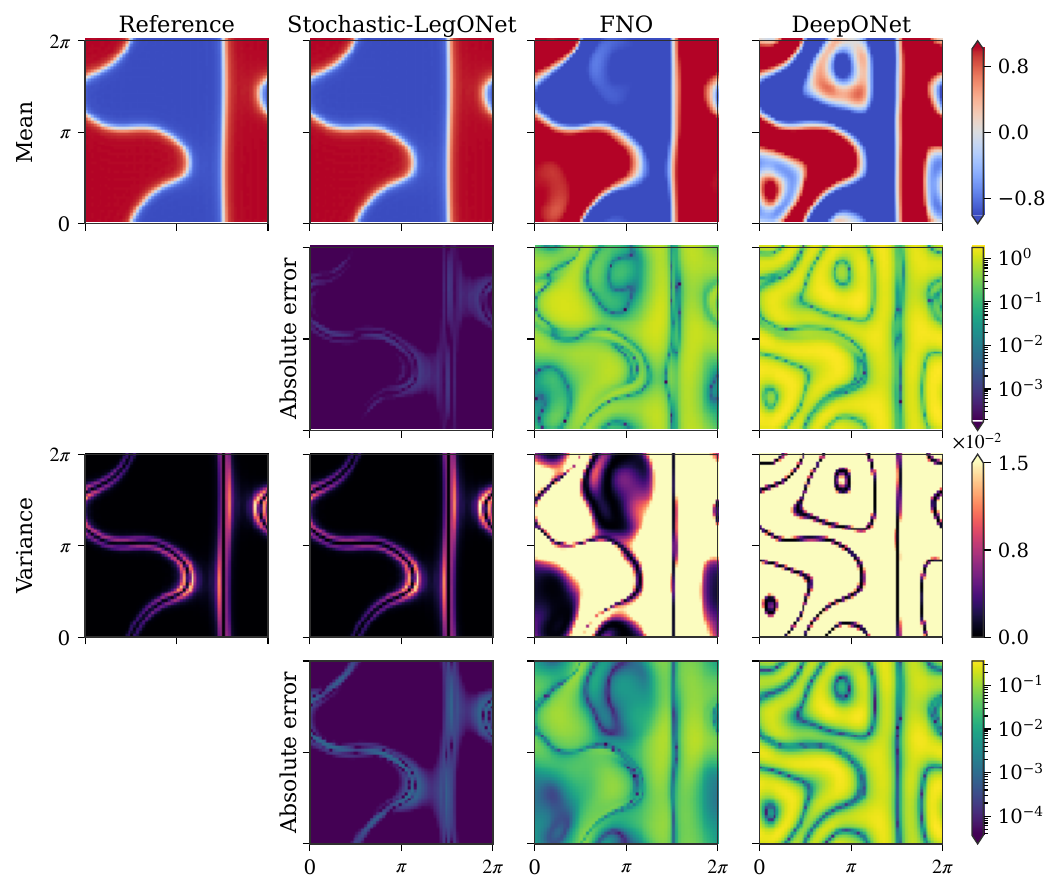}
\caption{Allen--Cahn, \(M=2^{17}\), \(T=5\): mean and variance,
each followed by its absolute error, for the full-ensemble reference,
Stochastic-LegONet, FNO, and DeepONet. Scales are shared within rows
and logarithmic for errors. Mean and variance values outside the displayed
scales are clipped.}
\label{fig:ac_terminal_moments}
\end{figure}

\Cref{fig:ac_terminal_moments} compares the terminal mean and pointwise variance
fields with their absolute errors.  The reference mean is a two-phase pattern, and
the variance is confined to thin bands along the phase boundaries.
Stochastic-LegONet reproduces both fields, with errors concentrated near the phase
boundaries. FNO retains
the main pattern with amplitude errors and spurious features, while
DeepONet develops additional phase structures. Both baselines overpredict
variance away from the phase boundaries.

\FloatBarrier

\subsection{Benchmark II: Stochastic Burgers}
\label{sec:burgers20}

The Burgers benchmark contains the two Hamiltonian transport blocks.  We use it
to test the operations that \Cref{sec:structure} adds for such blocks, to measure
what each operation of a block action contributes to the accuracy, and to check the
blockwise Hamiltonian structure (P2).
We consider the stochastic Burgers equation
\[
u_t+c_x(\bmxi)u u_x+c_y(\bmxi)u u_y
=\nabla\!\cdot\!\bigl(\kappa(\bx,\bmxi)\nabla u\bigr)+f(\bx,\bmxi),
\]
where \(\bmxi=(\xi_1,\ldots,\xi_{20})\) is uniformly distributed on
\(\Xi=[-1,1]^{20}\).  The forcing is thresholded in the random input,
\[
f(\bx,\bmxi)=1.5\sum_{j=1}^{8}s_{\zeta_j}(\xi_j)\phi_j(\bx),
\qquad
s_{\zeta}(z)=\min\{1,\max\{0,(z-\zeta)/0.30\}\},
\]
with \((\zeta_1,\ldots,\zeta_8)=(-0.4,-0.2,0,0.2,-0.4,-0.2,0,0.2)\).
The modes \(\phi_j\) are proportional to \(\sin x\), \(\sin y\),
\(\cos(x+y)\), \(\cos(x-y)\), \(\sin(2x+y)\), \(\sin(x+2y)\),
\(\cos(2x-y)\), and \(\cos(x-2y)\), normalized so that their coefficient vectors
are orthonormal.  The diffusivity is
\[
\kappa(\bx,\bmxi)=5\times10^{-3}
\left[1+\frac{0.30}{6}\sum_{j=1}^{6}\xi_{8+j}\chi_j(\bx)\right],
\]
where \(\boldsymbol\chi=(\cos x,\sin x,\cos y,\sin y,\cos(x+y),\sin(x-y))\).
The transport coefficients are \(c_x(\bmxi)=0.90+0.15\xi_{15}\) and
\(c_y(\bmxi)=0.45+0.10\xi_{16}\), and the initial state is
\[
\begin{aligned}
u_0(\bx,\bmxi)={}&0.12\cos x+0.10\sin y+0.08\cos(x-y)+0.05\sin(2x+y)\\
&+0.015\bigl[\xi_{17}\sin(2x-y)+\xi_{18}\cos(x+2y)\bigr]
\\
&+0.012\bigl[\xi_{19}\sin(2x+2y)+\xi_{20}\cos(2x-2y)\bigr].
\end{aligned}
\]
The blocks are ordered as transport in \(x\), transport in \(y\), forcing, and
diffusion, so that the composition \eqref{eq:general_composition} is
\[
\mathcal B_{H_x}^{h/2}\circ\mathcal B_{H_y}^{h/2}\circ\mathcal B_{F}^{h/2}
\circ\mathcal B_{D}^{h}\circ
\mathcal B_{F}^{h/2}\circ\mathcal B_{H_y}^{h/2}\circ\mathcal B_{H_x}^{h/2},
\]
and a macro-step contains two actions of each transport block.  The transport
blocks \(H_x\) and \(H_y\) and the diffusion block are those of \Cref{sec:training}, and
are advanced by the projected
Heun step of \Cref{app:finite_step_backend}; the forcing is a residual block.  All
tests use one ensemble of \(M=2^{17}\) samples.

\subsubsection{Ablation study}
We first examine what each operation of a block action contributes to the
accuracy: paired enrichment (\Cref{sec:candidate}), cotangent enrichment
(\Cref{sec:cotangent}), the skew correction MSC (\Cref{sec:msc}), and adaptive
recompression (\Cref{sec:recompression}).  Each operation is removed or replaced in
a rollout of 50 macro-steps to \(T=0.10\).
\Cref{tab:burgers20_mechanism_ablation} lists the terminal errors:
Stochastic-LegONet has the lowest state and variance errors of all variants.

\begin{table}[t]
\centering
\caption{Burgers, \(T=0.10\), \(M=2^{17}\): terminal errors of Stochastic-LegONet
and of the ablation variants against the full-ensemble reference.}
\label{tab:burgers20_mechanism_ablation}
\small\setlength{\tabcolsep}{3.5pt}
\begin{tabular}{@{}lcccc@{}}
\toprule
Variant & \(e_{\rm state}\) & \(e_{\rm mean}\) & \(e_{\rm var}\) & \(\widetilde W_1\) \\
\midrule
Stochastic-LegONet & \(3.724\times10^{-4}\) & \(1.233\times10^{-4}\) & \(6.551\times10^{-5}\) & \(3.012\times10^{-4}\) \\
\midrule
\multicolumn{5}{@{}l}{\emph{Component removal}}\\
Without paired enrichment & \(2.239\times10^{-3}\) & \(2.094\times10^{-4}\) & \(1.133\times10^{-4}\) & \(2.809\times10^{-4}\) \\
Without cotangent enrichment & \(1.128\times10^{-3}\) & \(4.452\times10^{-4}\) & \(2.917\times10^{-4}\) & \(4.470\times10^{-3}\) \\
Without MSC & \(1.617\times10^{-3}\) & \(1.419\times10^{-4}\) & \(5.664\times10^{-3}\) & \(1.581\times10^{-3}\) \\
Without cotangent enrichment and MSC & \(1.115\times10^{-2}\) & \(1.096\times10^{-2}\) & \(6.600\times10^{-4}\) & \(1.880\times10^{-1}\) \\
\midrule
\multicolumn{5}{@{}l}{\emph{Fixed capacity}}\\
\(r_\star=8\) & \(1.934\times10^{-2}\) & \(1.918\times10^{-4}\) & \(4.789\times10^{-2}\) & \(2.231\times10^{-2}\) \\
\(r_\star=12\) & \(6.149\times10^{-3}\) & \(2.152\times10^{-4}\) & \(1.110\times10^{-2}\) & \(2.971\times10^{-3}\) \\
\midrule
\multicolumn{5}{@{}l}{\emph{Alternative constructions}}\\
Field enrichment & \(3.946\times10^{-4}\) & \(1.121\times10^{-4}\) & \(7.581\times10^{-5}\) & \(4.204\times10^{-3}\) \\
Galerkin, without cotangent enrichment & \(3.869\times10^{-4}\) & \(1.395\times10^{-4}\) & \(1.876\times10^{-4}\) & \(4.681\times10^{-3}\) \\
Galerkin, with cotangent enrichment & \(3.897\times10^{-4}\) & \(1.669\times10^{-4}\) & \(8.017\times10^{-5}\) & \(1.633\times10^{-3}\) \\
\bottomrule
\end{tabular}
\end{table}

\paragraph{Enrichment and skew correction}
Each of the three operations on the candidate and on the reduced port improves
the accuracy.  Without paired enrichment, that is, with only the retained bases and
the predictors \eqref{eq:bug_predictors} in the candidates of the transport and
diffusion blocks, the state error increases by a factor of \(6.01\).  Without
cotangent enrichment or without MSC, it increases by factors of \(3.03\) and
\(4.34\), and without both by a factor of \(29.9\); removing MSC also increases the
variance error by a factor of \(86.5\).  The retained ranks are almost unchanged,
with \(r_{50}=15\) for Stochastic-LegONet and \(13\)--\(15\) for the four component removals.

Local diagnostics show the mechanism.  For a block action with entry state
\(X\), candidate projector \(\cP\), and left cotangent residual \(R_\Gamma\) of
\eqref{eq:left_cotangent_residual}, we measure
\begin{equation}
\eta_F
=\frac{\|(I-\cP)\mathcal F_i(X)\|_F}{\|\mathcal F_i(X)\|_F},
\qquad
\eta_\Gamma
=\frac{\|R_\Gamma\|_F}{\|\Gamma_H(X)\widehat V\|_F},
\qquad
\delta_{\rm str}
=\frac{\|\cJ_{\rm red}\,g-f_{\rm ord}^H\|_F}{\|f_{\rm ord}^H\|_F},
\label{eq:burgers_closure_diagnostics}
\end{equation}
the relative field-closure defect, the relative cotangent residual, and the
relative structured--Galerkin mismatch (\Cref{lem:mismatch}); the superscripts in
\(\delta_{\rm str}^{(0)}\) and \(\delta_{\rm str}^{(\mathrm{MSC})}\) refer to
\(\cJ_{\rm red}=\cJ_0\) and \(\cJ_{\rm MSC}\).  They are evaluated at the entry
states of Stochastic-LegONet in the macro-steps
\(n\in\{1,2,3,5,10,20,30,40,50\}\), which gives 36 transport and 9 diffusion block
actions, and we report medians.  Adding the paired directions to
the candidate \eqref{eq:field_candidate} lowers \(\eta_F\) in all 45 block actions,
to a median of \(0.526\) times its value without them for transport and \(0.348\)
times for diffusion.  In the transport block actions, cotangent enrichment
lowers \(\eta_\Gamma\) from \(9.32\times10^{-1}\) to \(6.26\times10^{-2}\) and
\(\delta_{\rm str}^{(0)}\) from \(8.49\times10^{-1}\) to \(1.20\times10^{-1}\), and
MSC lowers the mismatch further to \(1.84\times10^{-5}\).  Both \(\cJ_0\) and
\(\cJ_{\rm MSC}\) are skew-adjoint to roundoff, with
\(\norm{\cJ+\cJ^\ast}_{\rm HS}/\norm{\cJ}_{\rm HS}\le3.57\times10^{-16}\) for \(\cJ\in\{\cJ_0,\cJ_{\rm MSC}\}\).

\begin{figure}[t]
\centering
\includegraphics[width=\linewidth]{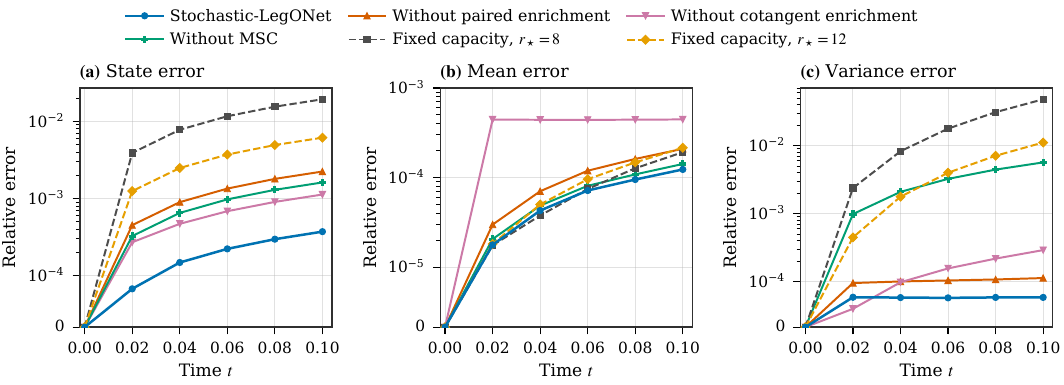}
\caption{Burgers ablations to \(T=0.10\), \(M=2^{17}\): relative (a) state,
(b) mean, and (c) variance errors against the full-ensemble reference for
Stochastic-LegONet, three of the component removals, and the two fixed capacities of
\Cref{tab:burgers20_mechanism_ablation}.}
\label{fig:burgers20_ablation}
\end{figure}

\paragraph{Rank adaptation}
Adaptive recompression is needed to follow the stochastic fluctuations as they
develop.  When the tolerance \eqref{eq:rank_tolerance} is replaced by a fixed
capacity, that is, by truncation to rank at most \(r_\star=8\) or \(12\), the state
error increases by factors of \(51.9\) and \(16.5\), and the variance error by
factors of \(731\) and \(169\), although \(r_\star=12\) is only three below the
adaptive median rank; the mean error less than doubles.
\Cref{fig:burgers20_ablation} shows the errors over time.  The state error of
Stochastic-LegONet is the lowest at every saved time, and its variance error stays
at the level reached in the first saved interval, whereas the variance errors of the
fixed-capacity variants and of the variant without MSC keep growing.

\paragraph{Cotangent and field directions}
The gain from cotangent enrichment comes from resolving the Hamiltonian
gradient, not from two additional physical directions.  To separate the two
effects, field enrichment replaces \(\Gamma_H(X)\) in
\eqref{eq:left_cotangent_residual} by the block field \(\cF_i(X)\) and adds
the same number \(q_\Gamma=2\) of directions to the same candidate
\eqref{eq:field_candidate}.  \Cref{tab:burgers_matched_directions} compares the two
completed candidates in the 36 transport block actions.  Field enrichment lowers
the field-closure defect by \(39\%\), but its cotangent residual is \(14.5\) times
larger, and its mismatch after MSC \(5.1\) times larger.  In the rollouts, the state,
mean, and variance errors of the two variants are close, while the distribution
error \(\widetilde W_1\) is \(14.0\) times smaller with cotangent enrichment
(\Cref{tab:burgers20_mechanism_ablation}).  Directions chosen for the gradient thus
give a more accurate law of the mean-square amplitude than directions that better
resolve the field itself.

\begin{table}[t]
\centering
\caption{Burgers: medians of the local diagnostics
\eqref{eq:burgers_closure_diagnostics} over the 36 transport block actions for
cotangent and field enrichment, each adding two physical directions.}
\label{tab:burgers_matched_directions}
\small\setlength{\tabcolsep}{4pt}
\begin{tabular}{@{}lcccc@{}}
\toprule
Candidate & \(\eta_F\) & \(\eta_\Gamma\) & \(\delta_{\rm str}^{(0)}\) & \(\delta_{\rm str}^{(\mathrm{MSC})}\)\\
\midrule
Cotangent enrichment (ours) & \(1.733\times10^{-2}\) & \(6.259\times10^{-2}\) & \(1.203\times10^{-1}\) & \(1.837\times10^{-5}\)\\
Field enrichment & \(1.057\times10^{-2}\) & \(9.076\times10^{-1}\) & \(8.734\times10^{-1}\) & \(9.320\times10^{-5}\)\\
\bottomrule
\end{tabular}
\end{table}

\paragraph{Structured and Galerkin fields}
With cotangent enrichment and MSC, the structured field
\eqref{eq:structured_field} reaches the accuracy of the Galerkin field
\(f_{\rm ord}^H\) of \Cref{rem:ord}, without scalar corrections \eqref{eq:H_scalar} over the 50 macro-steps of the ablation, and at a lower
cost.  The Galerkin variants use \(f_{\rm ord}^H\) at both Heun stages, with and
without cotangent enrichment.  Their state errors are close to that of Stochastic-LegONet, an accuracy that the
uncorrected structured field \(\cJ_0g\) does not reach
(\Cref{tab:burgers_ford}), and their distribution errors are larger, by a factor of
\(5.4\) with cotangent enrichment (\Cref{tab:burgers20_mechanism_ablation}).  The
Galerkin field does not conserve \(H_r\), so each of the 200 transport block actions
needs the scalar correction, whereas the structured variants
need none.  The structured field is also cheaper: the reduced port
is assembled once per block action, whereas each Galerkin stage applies the ambient
port and projects the result.  With cotangent enrichment in both,
Stochastic-LegONet is \(66.0\) times faster in the stage-field evaluation, \(1.34\)
times faster over the transport block actions, and \(1.25\) times faster over the
complete rollout.

\begin{table}[t]
\centering
\caption{Burgers, \(T=0.10\): accuracy, scalar correction, and cost of the
structured and Galerkin fields.  \(e_{\rm state}\) is the terminal state error of
\Cref{tab:burgers20_mechanism_ablation}; \(\max|\mu|\) is the largest correction in
\eqref{eq:H_scalar}, and zero if none is applied; \(t_{\rm field}\), \(t_H\), and
\(t_{\rm tot}\) are the cumulative wall times on one GPU of all stage-field
evaluations, of all 200 transport block actions, and of the complete rollout.}
\label{tab:burgers_ford}
\small\setlength{\tabcolsep}{4pt}
\begin{adjustbox}{max width=\linewidth}
\begin{tabular}{@{}lccccc@{}}
\toprule
Variant & \(e_{\rm state}\) & \(\max|\mu|\) & \(t_{\rm field}\) [s] & \(t_H\) [s] & \(t_{\rm tot}\) [s]\\
\midrule
Stochastic-LegONet & \(3.724\times10^{-4}\) & 0 & 0.150 & 50.0 & 68.0\\
Without MSC & \(1.617\times10^{-3}\) & 0 & 0.139 & 45.6 & 63.6\\
Without cotangent enrichment and MSC & \(1.115\times10^{-2}\) & 0 & 0.132 & 41.5 & 58.7\\
Galerkin, without cotangent enrichment & \(3.869\times10^{-4}\) & \(1.720\times10^{-4}\) & 8.88 & 63.4 & 81.5\\
Galerkin, with cotangent enrichment & \(3.897\times10^{-4}\) & \(9.299\times10^{-4}\) & 9.89 & 66.8 & 84.9\\
\bottomrule
\end{tabular}
\end{adjustbox}
\end{table}

\subsubsection{Rollout}
The second test examines accuracy, cost, and blockwise structure over a longer
horizon, \(T=1\) (500 macro-steps).  The supervision interval of the neural baselines is
\(0\le t\le0.25\).

\begin{figure}[t]
\centering
\includegraphics[width=0.7\linewidth]{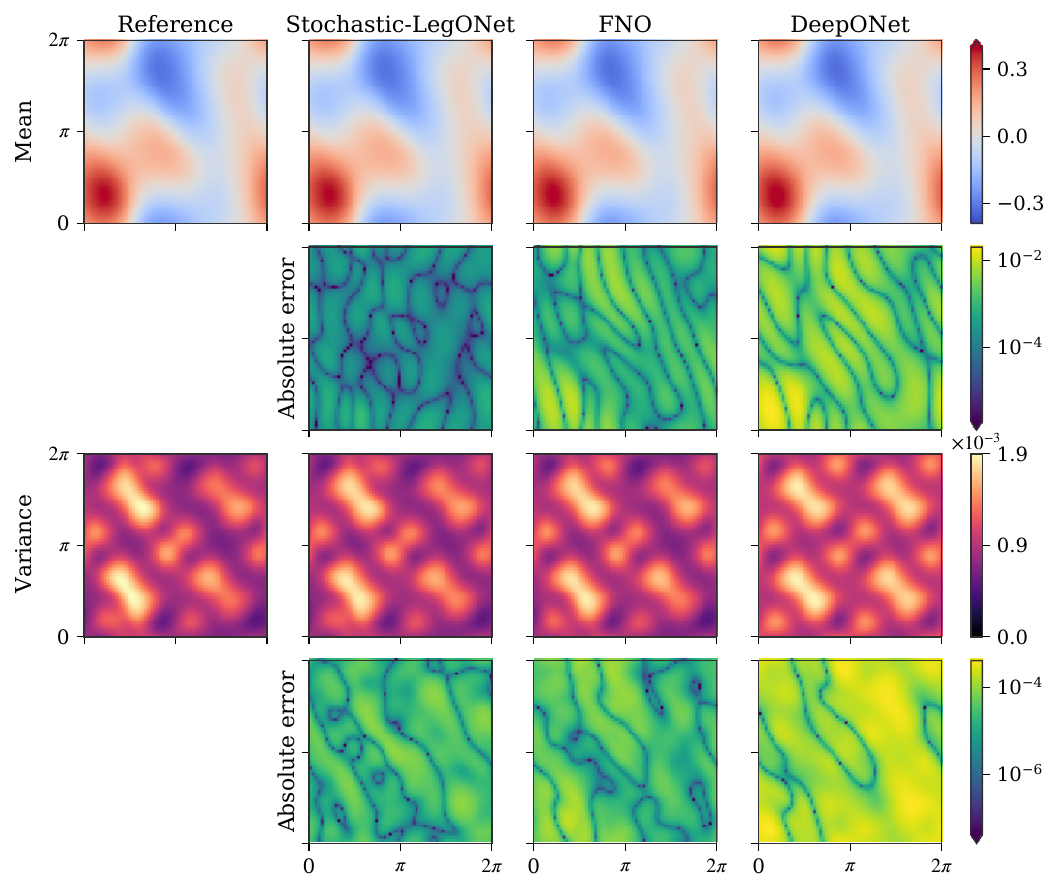}
\caption{Burgers, \(M=2^{17}\), \(T=1\): terminal mean and variance, displayed as in
\Cref{fig:ac_terminal_moments}.}
\label{fig:burgers20_fields_T1}
\end{figure}

Stochastic-LegONet has the lowest errors in all three quantities both at
\(t=0.25\), the end of the supervision interval, and at \(T=1\) (\Cref{tab:burgers20_comparison_T1}). At \(T=1\),
they are lower by factors of \(1.43\)--\(7.91\) than those of FNO and
\(5.01\)--\(18.6\) than those of DeepONet. In the terminal fields of \Cref{fig:burgers20_fields_T1}, it
reproduces the mean and the variance, with visibly smaller pointwise errors than
both baselines.

\begin{table}[t]
\centering
\caption{Burgers, \(M=2^{17}\), \(T=1\): errors at \(t=0.25\), the end of the supervision interval of the neural baselines, and at \(t=T\). Bold marks the lowest error in each column.}
\label{tab:burgers20_comparison_T1}
\small\setlength{\tabcolsep}{3.5pt}
\begin{adjustbox}{max width=0.90\linewidth}
\begin{tabular}{@{}lcccccc@{}}
\toprule
& \multicolumn{3}{c}{\(t=0.25\)} & \multicolumn{3}{c}{\(t=1\)}\\
\cmidrule(lr){2-4}\cmidrule(lr){5-7}
Method & \(e_{\rm state}\) & \(e_{\rm mean}\) & \(e_{\rm var}\)
& \(e_{\rm state}\) & \(e_{\rm mean}\) & \(e_{\rm var}\)\\
\midrule
Stochastic-LegONet & \(\mathbf{1.18\times10^{-3}}\) & \(\mathbf{2.73\times10^{-4}}\) & \(\mathbf{6.78\times10^{-3}}\) & \(\mathbf{8.65\times10^{-3}}\) & \(\mathbf{1.75\times10^{-3}}\) & \(\mathbf{2.97\times10^{-2}}\)\\
FNO & \(2.27\times10^{-3}\) & \(3.63\times10^{-4}\) & \(1.33\times10^{-2}\) & \(1.79\times10^{-2}\) & \(1.38\times10^{-2}\) & \(4.23\times10^{-2}\)\\
DeepONet & \(5.82\times10^{-3}\) & \(2.98\times10^{-3}\) & \(4.96\times10^{-2}\) & \(4.34\times10^{-2}\) & \(3.25\times10^{-2}\) & \(1.66\times10^{-1}\)\\
\bottomrule
\end{tabular}
\end{adjustbox}
\end{table}

This accuracy is reached with a retained rank that grows from \(5\) to
\(r(T)=21\), with \(r_{50}=15\), \(r_{95}=20\), and \(r_{\max}=27\); at the final
rank, the storage ratio \eqref{eq:cstore} is \(C_{\rm store}\approx87\).  The rollout
takes \(6.13\times10^2\)~s, against \(7.49\times10^3\)~s for the full ensemble, a
speedup of \(12.2\times\).

\begin{figure}[!tbp]
\centering
\includegraphics[width=\linewidth]{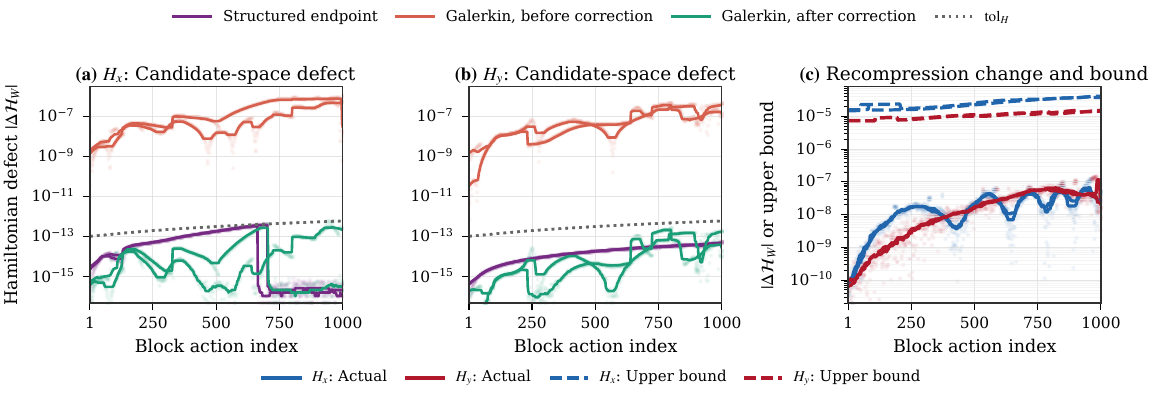}
\caption{Burgers, \(T=1\), \(M=2^{17}\): Hamiltonian conservation in the
transport block actions. (a), (b) Candidate-space defects
\(|\cH_W(X_+^{\rm cand})-\cH_W(X)|\) for \(H_x\) and \(H_y\), respectively,
comparing the structured endpoint with diagnostic Galerkin Heun endpoints
before and after scalar correction. Gray dotted curves show the per-action
tolerance \({\rm tol}_H\) of \eqref{eq:finite_step_contracts}.
(c) Absolute recompression changes
\(|\cH_W(X_+)-\cH_W(X_+^{\rm cand})|\) (solid) and bounds
\(L_{\rm seg}\norm{X_+-X_+^{\rm cand}}_F\) (dashed; \Cref{lem:trunc}).
Curves are 31-point running medians computed separately for the two Strang
positions of each block; faint points show individual candidate-space defects
and recompression changes.}
\label{fig:burgers20_structure_values}
\end{figure}

\paragraph{Blockwise structure}
Finally, we test (P2) for the transport blocks, which share the generator
\(H_B^\theta\) and hence the aggregate Hamiltonian \(\cH_W\) of
\eqref{eq:aggregate_energy}. \Cref{fig:burgers20_structure_values} separates
the candidate-space and recompression contributions in
\eqref{eq:structure_after_truncation} over the 1000 actions of each block.
At each action along the Stochastic-LegONet rollout, diagnostic Galerkin Heun
endpoints (\Cref{rem:ord}) are computed from the same entry state and
cotangent-enriched candidate as the structured endpoint, then discarded.

The structured endpoint satisfies \eqref{eq:finite_step_contracts} in
every action (panels (a) and (b)), with maximum defect
\(4.335\times10^{-13}\). Scalar correction \eqref{eq:H_scalar} is activated
in 317 of the 1000 \(H_x\) actions and in none of the \(H_y\) actions,
with \(\max|\mu|=5.10\times10^{-12}\).
The Galerkin defect before correction reaches \(1.020\times10^{-6}\), six orders
of magnitude larger; every Galerkin endpoint requires scalar correction, with
\(\max|\mu|=9.30\times10^{-4}\), to satisfy \eqref{eq:finite_step_contracts}.

Recompression (panel (c)) changes \(\cH_W\) by at most
\(1.550\times10^{-7}\). The ratio of the actual change to its bound
\(L_{\rm seg}\norm{X_+-X_+^{\rm cand}}_F\) is at most \(1.081\times10^{-2}\).
Here \(L_{\rm seg}\) is the constant
\(L_{\mathcal I}\) of \Cref{lem:trunc} for \(\cH_W\) on the segment joining
\(X_+^{\rm cand}\) and \(X_+\), computed as an upper bound of \(\norm{\nabla H_r}_F\)
between the two cores.
The Hamiltonian change of a block action is therefore dominated by
recompression, controlled by \eqref{eq:rank_tolerance}.

\subsection{Benchmark III: Mixed-law advection--diffusion--reaction}
\label{sec:adr60_mixedlaw}

The third benchmark combines all block types in one composition, with random
inputs of three different laws.  We use it to test the reuse of the frozen
generators in a new equation (P3) and the response of the retained rank to the
stochastic dimension (P1).
We consider the mixed-law advection--diffusion--reaction equation
\[
\begin{aligned}
u_t+c_x(\bmxi)u u_x+c_y(\bmxi)u u_y
&=\nabla\!\cdot\!\bigl(\kappa_m(\bx,\bmxi)\nabla u\bigr)\\
&\quad+\lambda(\bmxi)(u-u^3)+\gamma(\bmxi)f_0(\bx).
\end{aligned}
\]
The coordinates of \(\bmxi=(\xi_1,\ldots,\xi_{60})\in\Xi=[-1,1]^{60}\) are
independent:
\(\xi_1,\ldots,\xi_{56}\) are standard Gaussian variables truncated to
\([-1,1]\), \(\xi_{57},\xi_{58}\) are \(\mathcal U[-1,1]\), and
\(\xi_j=2B_j-1\) with \(B_j\sim\operatorname{Beta}(2,2)\) for
\(j=59,60\). The diffusivity activates \(m\in\{0,1,4,8,16,28\}\) mode pairs, so
that \(d_\xi=2m+4\) coordinates are active.  Using the wave vectors and weights of
\eqref{eq:ac_diffusivity}, set \(\bar\nu_j=\nu_j/Z_\kappa\) and
\(\varrho_j=(1+|\bk_j|^2)^{-3/4}\). For \(m\geq1\), define
\begin{equation}
\begin{aligned}
g_\kappa^{(m)}(\bx,\bmxi)
&=\sum_{j=1}^{m}\omega_j^{(m)}
\left[\xi_{2j-1}\cos(\bk_j\cdot\bx)
+\xi_{2j}\sin(\bk_j\cdot\bx)\right],\\
\omega_j^{(m)}
&=\varrho_j\left(\frac{\sum_{q=1}^{28}\bar\nu_q^2}
{\sum_{\ell=1}^{m}\varrho_\ell^2}\right)^{1/2},\\
\kappa_m(\bx,\bmxi)
&=0.018\exp\!\bigl(0.6g_\kappa^{(m)}(\bx,\bmxi)\bigr).
\end{aligned}
\label{eq:adr60_log_kappa}
\end{equation}
The normalization fixes \(\sum_{j=1}^{m}(\omega_j^{(m)})^2
=\sum_{j=1}^{28}\bar\nu_j^2\), preserving the expected spatial
\(L^2(\Omega)\) fluctuation energy of the log-diffusivity as its spectrum
broadens. For \(m=0\), \(g_\kappa^{(0)}=0\) and \(\kappa_0=0.018\).
The four other active coordinates set
\(c_x=0.55+0.15\xi_{57}\), \(c_y=0.30+0.10\xi_{58}\),
\(\lambda=0.45+0.15\xi_{59}\), and \(\gamma=0.04(1+0.25\xi_{60})\).

The initial state is the deterministic \(u_0\) of \Cref{sec:allencahn}, and
\(f_0(x,y)=\sin(x+y)+\tfrac12\cos(2x-y)\).
The blocks are ordered as transport in \(x\), transport in \(y\), reaction,
forcing, and diffusion, so that the composition \eqref{eq:general_composition} is
\[
\mathcal B_{H_x}^{h/2}\circ\mathcal B_{H_y}^{h/2}\circ\mathcal B_{R}^{h/2}\circ
\mathcal B_{F}^{h/2}\circ\mathcal B_{D}^{h}\circ\mathcal B_{F}^{h/2}\circ
\mathcal B_{R}^{h/2}\circ\mathcal B_{H_y}^{h/2}\circ\mathcal B_{H_x}^{h/2}.
\]
The transport, reaction, and diffusion blocks are those of \Cref{sec:training}
and are advanced by
the projected Heun step of \Cref{app:finite_step_backend}; the forcing is a
residual block.  All cases use one
ensemble of \(M=2^{15}\) samples, obtained from the Sobol points by the inverse
distribution functions, and 1000 macro-steps to \(T=2\).

\subsubsection{Rank response to stochastic dimension}
We first examine how the retained rank responds as more mode pairs are
activated.  The rank grows only
slightly: in \Cref{tab:adr60_dimension_rank}, a tenfold increase of \(d_\xi\), from
6 to 60, raises the median rank from 6 to 7, and \(r_{95}\) and \(r(T)\) from 9 to
12, while the state error stays below \(1\%\) and the variance error below
\(3\%\).

\begin{table*}[t]
\centering
\caption{ADR, \(M=2^{15}\), \(T=2\): retained ranks and terminal errors of
Stochastic-LegONet as the number \(m\) of active diffusivity mode pairs, and hence
\(d_\xi=2m+4\), increases.  The fluctuation energy of the log-diffusivity is the
same for all \(m\geq1\); for \(m=0\), the diffusivity is deterministic.}
\label{tab:adr60_dimension_rank}
\footnotesize
\setlength{\tabcolsep}{4pt}
\begin{tabular}{@{}rrrrrrccc@{}}
\toprule
\(d_\xi\) & \(m\) & \(r_{50}\) & \(r_{95}\) & \(r_{\max}\) & \(r(T)\)
& \(e_{\rm state}\) & \(e_{\rm mean}\) & \(e_{\rm var}\)\\
\midrule
4  & 0  & 5 & 7  & 7  & 7  & \(4.92\times10^{-3}\) & \(1.65\times10^{-4}\) & \(2.35\times10^{-2}\)\\
6  & 1  & 6 & 9  & 9  & 9  & \(7.12\times10^{-3}\) & \(2.53\times10^{-4}\) & \(2.32\times10^{-2}\)\\
12 & 4  & 7 & 10 & 11 & 10 & \(7.30\times10^{-3}\) & \(9.48\times10^{-5}\) & \(2.85\times10^{-2}\)\\
20 & 8  & 7 & 11 & 13 & 10 & \(7.78\times10^{-3}\) & \(1.38\times10^{-4}\) & \(2.61\times10^{-2}\)\\
36 & 16 & 7 & 12 & 13 & 11 & \(8.20\times10^{-3}\) & \(1.61\times10^{-4}\) & \(2.23\times10^{-2}\)\\
60 & 28 & 7 & 12 & 13 & 12 & \(8.57\times10^{-3}\) & \(1.55\times10^{-4}\) & \(1.99\times10^{-2}\)\\
\bottomrule
\end{tabular}
\end{table*}

\begin{figure*}[t]
\centering
\includegraphics[width=0.88\textwidth]{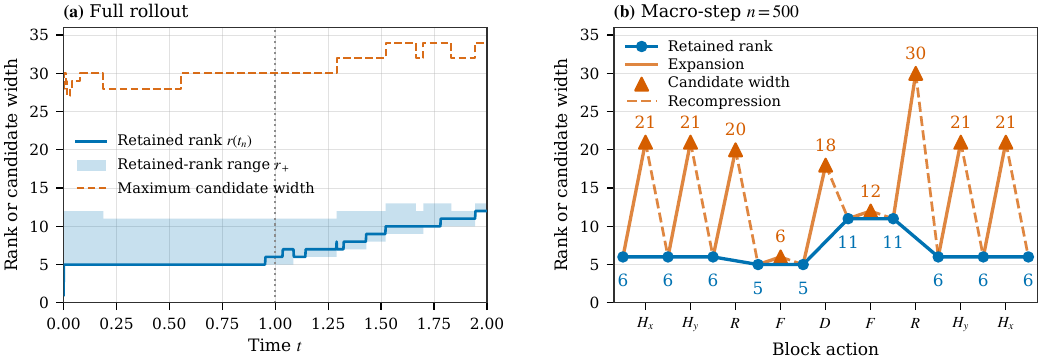}
\caption{Rank evolution for the \(d_\xi=60\) ADR problem with
the factor \(0.6\) in \eqref{eq:adr60_log_kappa}.
(a) Retained rank \(r(t_n)\) after each macro-step, with the range of
retained ranks \(r_+\) and maximum candidate width \(\max(r_U,r_V)\)
over its nine actions. The gray dotted line marks the step detailed in (b).
(b) At \(n=500\) (\(t_n=1\)), blue dots show the entry rank followed by nine
retained ranks; orange triangles show candidate widths, with solid segments
for expansion and dashed segments for recompression.}
\label{fig:adr60_rank_evolution}
\end{figure*}

The state passed between the blocks stays compact, and the candidate on which
a block action works remains small.  At \(d_\xi=60\), the retained rank never
exceeds 13, and the candidate width \(\max(r_U,r_V)\), which sets the work and
storage within a block action (\Cref{sec:cost}), never exceeds 34, far below
\(\min(K,M)=1849\) (\Cref{fig:adr60_rank_evolution}(a)).  Within macro-step \(n=500\)
(\Cref{fig:adr60_rank_evolution}(b)), the diffusion action enlarges rank 5 to a
candidate of width 18 and returns rank 11, and the second reaction action enlarges
rank 11 to width 30 and returns rank 6.  As in \Cref{sec:allencahn}, the blocks
excite different directions, and the tolerance \eqref{eq:rank_tolerance} of a later
block may remove them again.

The rank adapts to the solution and not to a preset budget.  When the factor
\(0.6\) in \eqref{eq:adr60_log_kappa} is raised to \(1.5\) at \(d_\xi=60\), the
smallest rank that captures \(99\%\) of the centered energy of the reference
ensemble at \(T=2\) increases from \(9\) to \(30\).  The retained rank follows, with
\(r(T)\) increasing from \(12\) to \(39\) and \(r_{\max}\) from \(13\) to \(42\),
and the state and variance errors change only from \(8.57\times10^{-3}\) and \(1.99\times10^{-2}\) to
\(9.94\times10^{-3}\) and \(2.15\times10^{-2}\).

\subsubsection{Reuse of frozen generators}
We next test (P3): the frozen diffusion generator and transport Hamiltonian are
reused in the five-block composition without loss of accuracy.  Replacing either or
both by their analytic counterparts in the \(d_\xi=60\) rollout changes the terminal
state by at most \(1.045\times10^{-4}\) relative to \(\norm{X_{\rm ref}(T)}_F\), and
leaves the state error, \(8.57\times10^{-3}\), and the retained ranks unchanged.

\subsubsection{Rollout}
Finally, we compare with the neural baselines at \(d_\xi=60\), with the supervision
interval \(0\le t\le1\); all
methods evolve autonomously to \(T=2\).

\begin{figure*}[!htbp]
\centering
\includegraphics[width=0.7\textwidth]{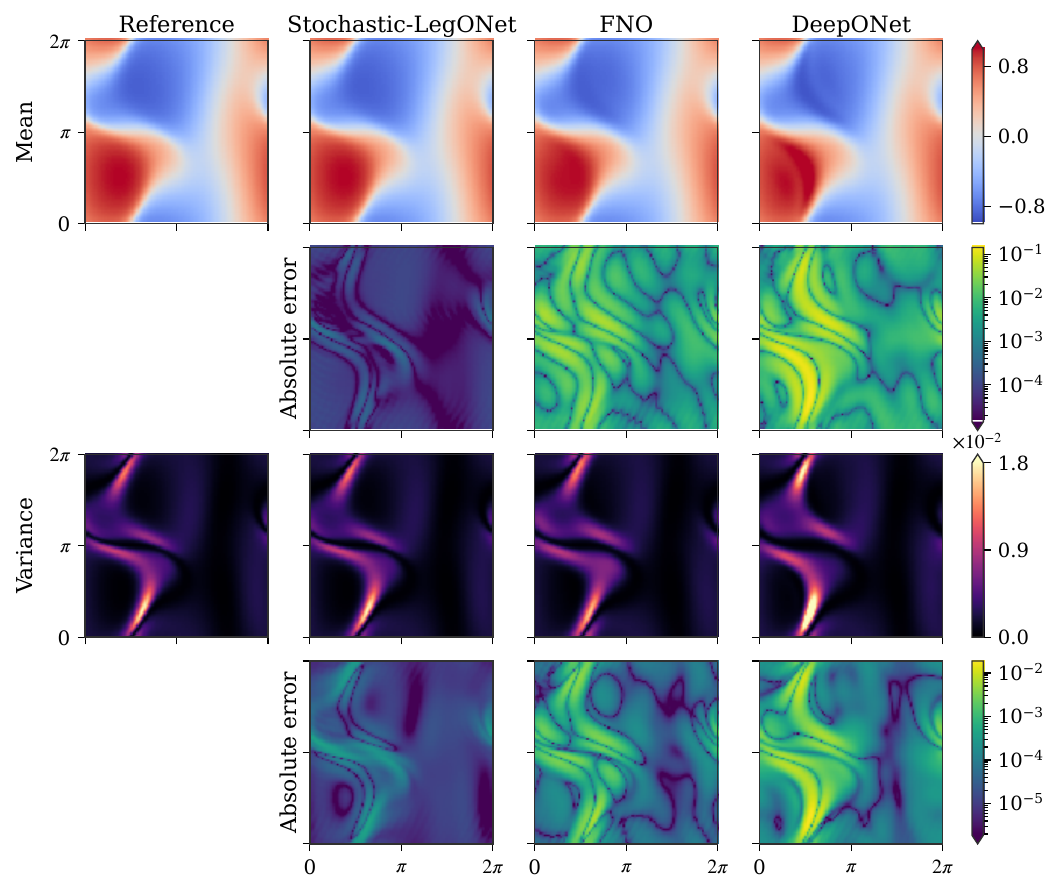}
\caption{ADR, \(d_\xi=60\), \(M=2^{15}\), \(T=2\): terminal mean and variance, displayed as in
\Cref{fig:ac_terminal_moments}.}
\label{fig:adr60_terminal_moments}
\end{figure*}

Stochastic-LegONet has the lowest errors in all three quantities at \(T=2\)
(\Cref{tab:adr60_rollout}), and its errors grow least after \(t=1\): the state error
increases by a factor of \(1.9\), against \(7.6\) for FNO and \(19\) for DeepONet.
At \(t=1\), the end of the supervision interval, the neural baselines have lower state
and variance errors, by factors of at most \(2.3\), and Stochastic-LegONet has the
lowest mean error. In the terminal
fields of \Cref{fig:adr60_terminal_moments}, it reproduces the mean and the
localized variance bands, with visibly smaller pointwise errors than both
baselines, and its distribution error is \(\widetilde W_1=1.89\times10^{-3}\).
This accuracy is reached with retained ranks \(r_{95}=12\) and \(r_{\max}=13\), a
storage ratio \(C_{\rm store}\approx146\) at the final rank by \eqref{eq:cstore}.  The
rollout takes \(2.18\times10^3\)~s, against \(1.10\times10^4\)~s for the full
ensemble, a speedup of \(5.04\times\).

\begin{table}[t]
\centering
\caption{ADR, \(d_\xi=60\), \(M=2^{15}\), \(T=2\): errors at \(t=1\), the end of the supervision interval of the neural baselines, and at \(t=T\). Bold marks the lowest error in each column.}
\label{tab:adr60_rollout}
\small\setlength{\tabcolsep}{3.5pt}
\begin{adjustbox}{max width=0.90\linewidth}
\begin{tabular}{@{}lcccccc@{}}
\toprule
& \multicolumn{3}{c}{\(t=1\)} & \multicolumn{3}{c}{\(t=2\)}\\
\cmidrule(lr){2-4}\cmidrule(lr){5-7}
Method & \(e_{\rm state}\) & \(e_{\rm mean}\) & \(e_{\rm var}\)
& \(e_{\rm state}\) & \(e_{\rm mean}\) & \(e_{\rm var}\)\\
\midrule
Stochastic-LegONet & \(4.56\times10^{-3}\) & \(\mathbf{4.89\times10^{-5}}\) & \(9.92\times10^{-3}\) & \(\mathbf{8.57\times10^{-3}}\) & \(\mathbf{1.55\times10^{-4}}\) & \(\mathbf{1.99\times10^{-2}}\)\\
FNO & \(3.01\times10^{-3}\) & \(1.73\times10^{-4}\) & \(7.01\times10^{-3}\) & \(2.29\times10^{-2}\) & \(1.91\times10^{-2}\) & \(2.55\times10^{-1}\)\\
DeepONet & \(\mathbf{2.73\times10^{-3}}\) & \(1.74\times10^{-4}\) & \(\mathbf{4.39\times10^{-3}}\) & \(5.09\times10^{-2}\) & \(4.30\times10^{-2}\) & \(6.72\times10^{-1}\)\\
\bottomrule
\end{tabular}
\end{adjustbox}
\end{table}

\FloatBarrier

\section{Conclusions}
\label{sec:conclusion}

Stochastic-LegONet propagates uncertainty through PDEs assembled from reusable
blocks: generators learned once and frozen act on one low-rank factorization of the
weighted ensemble, whose rank adapts within every block action.  Paired enrichment adds
the directions that are new in both bases, and, for Hamiltonian blocks, cotangent
enrichment and a minimum-norm skew correction reduce the mismatch between the
structure-preserving reduced field and the Galerkin field.  Each dissipative or
Hamiltonian block keeps its dissipation or conservation after recompression, up to
explicit tolerances, and a finite-horizon error bound separates the block approximation,
closure, mismatch, integration, and recompression errors.

The experiments support these properties.  The same frozen generators are
reused across the Allen--Cahn, Burgers, and advection--diffusion--reaction problems
without retraining, with terminal state errors below \(0.9\%\) against the full
ensemble in the three rollout comparisons, speedups of \(5.04\)--\(19.2\times\), and lower terminal errors than FNO and
DeepONet time-steppers trained for each problem.  The cost follows \(K+M\) and not
\(KM\): a \(16\)-fold larger ensemble increases the runtime by \(1.71\times\),
against \(15.0\times\) for the full ensemble.  The Burgers ablations show that every
component is needed, since removing paired enrichment, cotangent enrichment, the
skew correction, or rank adaptation increases the state error by factors of
\(3.03\) to \(51.9\) (\Cref{sec:burgers20}).

Three extensions remain.  The acceleration applies to separable coefficient
ports and polynomial generators; sparse sampling of the nonlinear terms
\cite{ChaturantabutSorensen2010DEIM,DonelloEtAl2023TDBCUR}, constructed to keep the
generator gradient compatible with the port, could extend it to non-polynomial generators.
The work of a block action scales with the candidate width; selecting enrichment and
recompression from the field and cotangent defects, together with the estimated work of
a block, would let the adaptivity control cost as well as storage.  The error bound of
\Cref{thm:error} is first order in the time step; a second-order variant could combine a
higher-order recompression tolerance with midpoint constructions of both the candidate
bases and the corrected Poisson port, extending the midpoint approach of
\cite{CerutiEinkemmerKuschLubich2024}.

\begingroup
\makeatletter
\renewcommand\section{\@startsection{section}{1}{\z@}{9\p@ \@plus 3\p@ \@minus 2\p@}{3\p@ \@plus 2\p@ \@minus \p@}{\normalsize\bfseries\boldmath}}
\makeatother

\section*{Data and code availability}

The implementation, the training-data generators, and the pretrained blocks are available at \url{https://github.com/kxrcindy2000/Stochastic-LegONet}.

\section*{CRediT authorship contribution statement}
\textbf{Cindy Xiangrui Kong:} Conceptualization, Methodology, Software, Investigation, Validation, Visualization, Writing -- original draft, Writing -- review \& editing.
\textbf{Yueqi Wang:} Conceptualization, Methodology, Software, Investigation, Validation, Visualization, Writing -- original draft, Writing -- review \& editing.
\textbf{Guang Lin:} Conceptualization, Methodology, Supervision, Project administration, Funding acquisition, Writing -- review \& editing.

\section*{Declaration of competing interest}
The authors declare that they have no known competing financial interests or personal relationships that could have appeared to influence the work reported in this paper.

\section*{Declaration of generative AI and AI-assisted technologies in the manuscript preparation process}
During the preparation of this work, the authors used Claude (Anthropic), ChatGPT (OpenAI), and Codex (OpenAI) for language editing, manuscript organization, literature searches, and reference checking. The authors reviewed and edited the resulting content and take full responsibility for the content of the published article.

\section*{Acknowledgments}
We gratefully acknowledge the support from DARPA MATHBAC program under grant number: HR0011-26-3-E152, the National Science Foundation (DMS-2533878, DMS-2053746, DMS-2134209, ECCS-2328241, CBET-2347401, and OAC-2311848), and U.S.~Department of Energy (DOE) Office of Science Advanced Scientific Computing Research program under the ``Uncertainty Quantification for Multifidelity Operator Learning (MOLUcQ)'' project (Project No. 81739), DE-SC0023161, the SciDAC LEADS Institute, and DOE--Fusion Energy Science, under grant number: DE-SC0024583.

\endgroup

\appendix
\crefalias{section}{appendix}
\crefalias{subsection}{subappendix}
\renewcommand{\theproposition}{\Alph{section}.\arabic{proposition}}
\renewcommand{\theremark}{\Alph{section}.\arabic{remark}}
\setcounter{table}{0}\setcounter{figure}{0} \renewcommand{\theHtable}{\Alph{section}.\arabic{table}}\renewcommand{\theHfigure}{\Alph{section}.\arabic{figure}} \section{Supervised neural time-stepper baselines}
\label{app:baselines}

For each benchmark, conditional FNO and DeepONet time-steppers are trained on
trajectories of the full-ensemble solver.  The input is the current field and the
static coefficient channels of Table~\ref{tab:baseline-setup}, normalized with
training-set statistics.  With \(\mathcal M_\theta\) the network output, the update over one step of size \(0.01\) is
\(\widehat u_{n+1}=\widehat u_n+0.01\,\mathcal M_\theta(\widehat u_n;\text{coefficients})\),
and training minimizes the squared relative \(L^2\) error of \(\widehat u_{n+j}\),
averaged over five-step recurrent windows, \(j=1,\ldots,5\).  The FNO has four Fourier
layers with 12 retained modes per spatial direction and width 48 (64 for ADR);
DeepONet has a periodic convolutional branch and a periodic-coordinate trunk with
latent rank 256.  Models are selected on validation data only, and the training,
validation, and test coefficient samples are disjoint.  Evaluation is closed loop,
without teacher forcing or intermediate reference correction, and extends beyond the
supervision interval in all three benchmarks.  The remaining architecture and
optimization settings are provided with the code (Data and code availability).

\begin{table}[t]
	\centering
	\caption{Supervised time-stepper configurations and optimization wall times
		(FNO/DeepONet). Static channels exclude the current field;
		\(N_{\rm tr}/N_{\rm val}\) are the numbers of training and validation
		trajectories.  Times exclude
		trajectory generation, architecture screening, and final evaluation.}
	\label{tab:baseline-setup}
	\small
	\setlength{\tabcolsep}{6pt}
	\begin{tabular}{@{}lclccc@{}}
		\toprule
		Benchmark & Grid & Static channels & $N_{\rm tr}/N_{\rm val}$
		& Supervision & Time [\(10^3\) s] \\
		\midrule
		Allen--Cahn & $64^2$ & $\kappa,\lambda$
		& $4096/512$ & $[0,1]$ & \(3.26/5.89\) \\
		Burgers & $64^2$ & $\kappa,f,c_x,c_y$
		& $4096/512$ & $[0,0.25]$ & \(2.50/2.96\) \\
		ADR & $96^2$ & $\kappa,\gamma f_0,c_x,c_y,\lambda$
		& $4096/512$ & $[0,1]$ & \(3.62/3.61\) \\
		\bottomrule
	\end{tabular}
\end{table}

\section{Proofs}
\label{app:proofs}

\paragraph{Proof of \Cref{prop:msc}}
We first show that \(d\in\Range(\cJ_0)\) and \(\ip{g_v}{d}_F=0\).  By construction, \(f_v,g_v\in\Range(\cJ_0)\), and \(\cJ_0 g\in\Range(\cJ_0)\), so \(d\in\Range(\cJ_0)\).  Since \((I-\Pi)g\in\Ker(\cJ_0)\perp\Range(\cJ_0)\),
\(\ip{g_v}{\cJ_0 g}_F=\ip{g}{\cJ_0 g}_F=0\) by skew-adjointness, and \(\ip{g_v}{f_\star}_F=0\) by the choice of \(\alpha\); hence \(\ip{g_v}{d}_F=0\).
(i) Skew-adjointness and the rank bound are read off \eqref{eq:msc}.  If \(Z\in\Ker(\cJ_0)\), then \(Z\perp g_v\) and \(Z\perp d\), since both lie in \(\Range(\cJ_0)\), so \(\Delta\cJ Z=0\); the range of \(\Delta\cJ\) lies in \(\operatorname{span}\{d,g_v\}\subseteq\Range(\cJ_0)\).
(ii) \(\Delta\cJ g=d\,\ip{g_v}{g}_F/\norm{g_v}_F^2-g_v\ip{d}{g}_F/\norm{g_v}_F^2=d\), because \(\ip{g_v}{g}_F=\norm{g_v}_F^2\) and \(\ip{d}{g}_F=\ip{d}{g_v}_F=0\).  Thus \(\cJ_{\rm MSC}g=\cJ_0g+d=f_\star\).
(iii) Let \(e_1=g_v/\norm{g_v}_F\) and, for \(d\neq0\), \(e_2=d/\norm{d}_F\).  Any skew-adjoint \(\mathcal A\) with \(\mathcal Ag_v=d\) satisfies \(\mathcal Ae_1=(\norm{d}_F/\norm{g_v}_F)e_2\) and \(\ip{e_1}{\mathcal Ae_2}_F=-\ip{\mathcal Ae_1}{e_2}_F=-\norm{d}_F/\norm{g_v}_F\).  Hence \(\norm{\mathcal A}_{\rm HS}^2\ge\norm{\mathcal Ae_1}_F^2+\norm{\mathcal Ae_2}_F^2\ge2\norm{d}_F^2/\norm{g_v}_F^2\), with equality iff \(\mathcal Ae_2=-(\norm{d}_F/\norm{g_v}_F)e_1\) and \(\mathcal A\) vanishes on \(\operatorname{span}\{e_1,e_2\}^\perp\).  The operator \eqref{eq:msc} is this rotation.  For \(d=0\), \(\Delta\cJ=0\) is minimal.  Finally, by \eqref{eq:visible_gf}, \(f_\star\) is the orthogonal projection of \(f_{\rm ord}^H\) onto \(\Range(\cJ_0)\cap g_v^\perp\), which contains \(\cJ_0g\) as shown above; hence \(d\) is the projection of \(f_{\rm ord}^H-\cJ_0g\) onto this subspace, and \(\norm{d}_F\le\norm{\cJ_0g-f_{\rm ord}^H}_F\).
(iv) By (iii), \(f_\star\) is the orthogonal projection of \(f_{\rm ord}^H\) onto \(\Range(\cJ_0)\cap g_v^\perp\), which contains \(\cJ_0g\). Hence the first inequality of \eqref{eq:msc_entry_bound} follows from the best-approximation property. With \(\Gamma=\Gamma_H(X)\), \Cref{lem:mismatch} and the isometry of \(\cL\) give
\[
\norm{\cJ_0g-f_{\rm ord}^H}_F
=\norm{\cL^\ast\mathscr J(I-\cP)\Gamma}_F
\le\norm{\mathscr J}\,\norm{(I-\cP)\Gamma}_F,
\]
which proves the second inequality. \qed

\paragraph{Proof of \Cref{lem:onestep}}
Write \(X_+=\mathcal B_i^{h_i}(X)\), \(X_+^{\rm cand}=\cL Q_+\), and \(Y(\tau)=\cL q(\tau)\).  Then
\[
\begin{aligned}
\norm{X_+-\varphi_i^{h_i}(X)}_F
\le{}&
\norm{X_+-X_+^{\rm cand}}_F
+\norm{\cL(Q_+-q(h_i))}_F\\
&+\norm{Y(h_i)-\varphi_i^{h_i}(X)}_F .
\end{aligned}
\]
The first term is bounded by \Cref{lem:trunc}, the second by (A4), since \(\cL\) is an isometry.  For the third, \(Y(0)=\cL\cL^\ast X=X\), and
\[
\begin{aligned}
\dot Y&=\cP\cF_i^\theta(Y)+\cL m_i(q)
=\cF_i(Y)+\varpi(\tau),\\
\varpi&:=\bigl[\cF_i^\theta(Y)-\cF_i(Y)\bigr]-(I-\cP)\cF_i^\theta(Y)+\cL m_i(q).
\end{aligned}
\]
Hence \(e(\tau)=Y(\tau)-\varphi_i^\tau(X)\) satisfies \(\dot e=\cF_i(Y)-\cF_i(\varphi_i^\tau(X))+\varpi\), \(e(0)=0\).  Gr\"onwall's inequality with (A1) gives \(\norm{e(h_i)}_F\le h_ie^{L_ih_i}\sup_\tau\norm{\varpi}_F\), and \(\norm{\varpi}_F\le\eps_i\) by (A2) and (A5). \qed

\paragraph{Proof of \Cref{thm:error}}
Let \(e_n=\norm{\widetilde X_n-X(t_n)}_F\).  Then
\[
\begin{aligned}
e_{n+1}\le{}&\norm{\widetilde\cS_h(\widetilde X_n)-\cS_h(\widetilde X_n)}_F
+\norm{\cS_h(\widetilde X_n)-\varphi^h(\widetilde X_n)}_F\\
&+\norm{\varphi^h(\widetilde X_n)-\varphi^h(X(t_n))}_F .
\end{aligned}
\]
The third term is at most \(e^{Lh}e_n\) by (A1), the second at most \(C_{\rm split}h^3\).  For the first, the exact block flows are Lipschitz with constants \(e^{L_ih_i}\), whose product over the composition is \(e^{Lh}\) because every block receives total time \(h\); composing \Cref{lem:onestep} over the \(2N_{\rm blk}-1\) block actions gives
\(\norm{\widetilde\cS_h(Y)-\cS_h(Y)}_F\le e^{Lh}\sum_{\rm actions}\delta_{i}^{\rm blk}\), where \(\delta_i^{\rm blk}\) is the right-hand side of \eqref{eq:onestep_defect} with \(h_i\in\{h/2,h\}\).  Hence \(e_{n+1}\le e^{Lh}e_n+\Delta_n\), \(\Delta_n=C_{\rm split}h^3+e^{Lh}\sum_{\rm actions}\delta_{i,n}^{\rm blk}\), and the discrete Gr\"onwall inequality gives \(e_N\le e^{LT}(e_0+\sum_{n<N}\Delta_n)\).  Bounding the sum by \(N\max_n\Delta_n\) with \(N=T/h\) and \(h_i\le h\) yields \eqref{eq:global_error}. \qed

\section{Numerical implementation}
\label{app:numerical_implementation}

\subsection{Candidate construction and recompression}
\label{app:candidate_parameters}

Numerical orthogonalization \(\orth[\cdot]\) discards singular values below
\(10^{-12}+10^{-10}\sigma_1\), with \(\sigma_1\) the largest singular value.  The
paired normal residual \eqref{eq:residual_lowrank} is decomposed from the projected factors of the block field (\Cref{sec:cost}); the acceptance fraction of the direct SVD is \(1\%\).  In the Allen--Cahn
diffusion block, the norm \(\norm{\cF_i(X)}_F\) in \eqref{eq:rank_tolerance} is
replaced by a lower bound computed from the candidate factors, which tightens the
tolerance.

\subsection{Finite-step integration}
\label{app:finite_step_backend}

On the frozen candidate, the projected Heun step starts from a Heun step for the reduced field \(f_i\) of the block:
\(k_1=f_i(Q_0)\), \(k_2=f_i(Q_0+h_ik_1)\), and
\(Q_{\rm RK}=Q_0+\tfrac{h_i}{2}(k_1+k_2)\). The zero correction is tested first: if \(Q_{\rm RK}\) meets the scalar-target tolerance and the step acceptance checks, it is kept, \(Q_+=Q_{\rm RK}\). Otherwise,
the endpoint is shifted by a scalar correction, as in relaxation and projection methods
\cite{RanochaKetcheson2020,RanochaLocziKetcheson2020,NajafianVermeire2025}.  For a
Hamiltonian block,
\begin{equation}
	Q_{+}=Q_{\rm RK}+\mu\,n_{\mathcal V},
	\qquad
	H_r(Q_{+})=H_r(Q_0),
	\label{eq:H_scalar}
\end{equation}
where \(n_{\mathcal V}\) is the normalized projection of
\(\nabla H_r(Q_{\rm RK})\) onto \(\mathcal V\), the numerically resolved span of \(\{k_1,k_2\}\), orthonormalized by \(\orth[\cdot]\). The scalar \(\mu\) is obtained by a safeguarded root solve initialized at \(\mu=0\).
For a dissipative block, \(H_r\) is replaced by \(E_r\), and the target value \(H_r(Q_0)\) by
\(E_{\rm tar}=E_r(Q_0)+\tfrac{h_i}{2}[\ip{\nabla E_r(Q_0)}{k_1}_F+\ip{\nabla E_r(Q_0+h_ik_1)}{k_2}_F]\).
The tolerances in \eqref{eq:finite_step_contracts} are
\({\rm tol}_H=10^{-13}+10^{-12}|H_r(Q_0)|\) and
\({\rm tol}_E=10^{-13}+10^{-12}|E_{\rm tar}|\).

If the correction is ill-conditioned or no finite endpoint passes the step acceptance checks, the substep is restarted from \(Q_0\) with an AVF step, which, with frozen reduced operators, conserves \(H_r\) for a skew-adjoint operator and does not increase \(E_r\) for a positive semidefinite metric.  Every accepted endpoint thus satisfies \eqref{eq:finite_step_contracts}.  Allen--Cahn uses AVF for both blocks; Burgers and ADR use the projected Heun step.  No AVF restart occurs in the Burgers rollout, and two occur in the \(d_\xi=60\) ADR rollout with the factor \(0.6\) in \eqref{eq:adr60_log_kappa}.

\section{Block training and diffusivity representation}
\label{app:block_training}

Each generator uses independently sampled spectral-prior datasets of
\(20{,}000/2{,}000/2{,}000\) training/validation/test states,
without benchmark trajectories.
The optimization wall times on one Quadro RTX 8000 GPU were at most \(80.7\)~s for
the diffusion generator and \(67.6\)~s for the transport Hamiltonian.  The optimization settings are
provided with the code (Data and code availability).

\paragraph{Diffusion generator}
In \eqref{eq:learned_diffusion_generator}, \(C_\theta=\diag(\operatorname{softplus}(\theta_1),\ldots,\operatorname{softplus}(\theta_K))\), giving \(1849\) trainable
parameters. Training targets the unit-diffusivity
Laplacian.

\paragraph{Hamiltonian generator}
The generator in \eqref{eq:learned_burgers_hamiltonian} is
\[
H_B^{\theta}(\ba)
=
\frac{\beta_{\theta}}{6}
\sum_{\bx\in\mathcal T}
\bigl(\mathcal K_{\theta}u(\ba)\bigr)_{\bx}^3,
\]
with a learned amplitude \(\beta_\theta\) and a learned even self-adjoint spectral filter \(\mathcal K_\theta\).
Training uses a \(96^2\) grid with the cutoff of \Cref{sec:training}. The same trained parameters are used for ADR on the \(96^2\) grid and Burgers on the \(64^2\) grid, with the same retained Fourier modes.
The filter is a \(2\)-\(16\)-\(16\)-\(1\) tanh multilayer perceptron of the features
\((k_x^2+k_y^2)/21^2\) and \(k_x^2k_y^2/21^4\).
Including the filter offset, scale, and Hamiltonian amplitude
\(\beta_\theta\), the model has \(340\) trainable parameters.

\paragraph{Diffusivity representation}
The POD mean and modes are constructed from \(4096\) independent
coefficient-field realizations, and reconstruction is assessed on a
disjoint set of \(2048\) realizations.
For the ADR case with the factor \(1.5\) in \eqref{eq:adr60_log_kappa}, the POD basis is
refitted, with a relative ensemble Frobenius reconstruction error of \(5.70\times10^{-4}\).

\begingroup
\setlength{\bibsep}{0pt}
\renewcommand{\bibfont}{\small}
\urlstyle{same}
\bibliographystyle{elsarticle-num}
\bibliography{refs}
\endgroup

\end{document}